\documentclass[leqno,12pt]{amsart}
\usepackage{amssymb}
\usepackage{amsmath}
\usepackage{enumerate}
\usepackage{amsfonts}
\usepackage{hyperref}
\usepackage{cancel}
\usepackage{multicol}
\usepackage{booktabs}
\usepackage{array, xcolor}
\usepackage{colortbl}
\usepackage{float}
\usepackage[normalem]{ulem}
\usepackage{soul}
\usepackage{tikz}

\usepackage[T1]{fontenc}
\usepackage[utf8]{inputenc}

\usepackage{amsmath,amsthm}
\usepackage{graphicx}
\usepackage{tikz,tikz-cd}

\usepackage[
    a4paper,
    left=20mm,
    right=20mm,
    top=20mm,
    bottom=20mm,
    includeheadfoot
]{geometry}

\usepackage{scalerel,stackengine}
\stackMath
\newcommand{\reallywidecheck}[1]{%
  \savestack{\tmpbox}{\stretchto{%
    \scaleto{%
      \scalerel*[\widthof{\ensuremath{#1}}]%
        {\kern-.6pt\bigwedge\kern-.6pt}%
        {\rule[-\textheight/2]{1ex}{\textheight}}%
    }{\textheight}%
  }{0.5ex}}%
  \stackon[1pt]{#1}{\scalebox{-1}{\tmpbox}}%
}

\usepackage{hyperref}

\hypersetup{
    colorlinks=true,
    linkcolor= blue,
    citecolor =cyan,
    urlcolor = teal,
}

\usepackage{imakeidx}
\makeindex[name=Const, title=Constants]
\makeindex[name=Other, title=List of symbols]

\newtheorem{theorem}[equation]{Theorem}
\newtheorem{corollary}[equation]{Corollary}
\newtheorem{lemma}[equation]{Lemma}
\newtheorem{proposition}[equation]{Proposition}

\numberwithin{equation}{section}

\begin{document}

\title[Lipschitz-Zygmund Spaces for One-Dimensional Schr\"odinger Operators]{Lipschitz-Zygmund Spaces for One-Dimensional Schr\"odinger Operators: Critical Scales and Sharp Potential Conditions}

\begin{abstract}
Let $L=-d^2/dx^2+V$ on $\mathbb R$, where $V$ is nonnegative,
locally integrable, and not identically zero. We characterize
the potentials for which the heat semigroup of $L$ and classical
second differences define the same Lipschitz--Zygmund space of
order $\beta$, with the common size condition
$\rho^{-\beta}f\in L^\infty(\mathbb R)$. Here $\rho(x)$ is the
critical radius determined by
$\rho(x)\int_{x-\rho(x)}^{x+\rho(x)}V(y)\,dy=1$.
For $0<\beta\leq1$, the two norms are equivalent with constants
depending only on $\beta$. For $1<\beta<2$, they are equivalent
if and only if
\[
    r\int_{x-r}^{x+r}V(y)\,dy
    \leq C\left(\frac{r}{\rho(x)}\right)^\beta,
    \qquad x\in\mathbb R,\quad 0<r\leq\rho(x).
\]
The proof relates this condition to the small-time behavior of
$1-e^{-tL}\mathbf1(x)$. We also construct a smooth potential
$V\geq1$ with $\rho(x)\simeq1$ for which the constant function
$\mathbf1$ fails to belong to the semigroup space for every
$1<\beta<2$.
\end{abstract}



\author[Agnieszka Hejna-Łyżwa]{Agnieszka Hejna-Łyżwa}

\address{Agnieszka Hejna-Łyżwa, Uniwersytet Wroc\l awski,
Instytut Matematyczny,
Pl. Grunwaldzki 2,
50-384 Wroc\l aw,
Poland}
\email{hejna@math.uni.wroc.pl}

\maketitle
\enlargethispage{0.37cm}
\maketitle
\thispagestyle{empty}

\section{Introduction}\label{sec:introduction}

\subsection{Classical and Schr\"odinger Lipschitz spaces}

For $0<\beta<1$, classical Lipschitz regularity of order $\beta$
is described by the rate at which the first differences
$f(\cdot+h)-f(\cdot)$ tend to zero as $h\to0$. At $\beta=1$,
the second difference condition introduced by Zygmund
\cite{Zygmund1945} gives the class of functions satisfying
\[
    \sup_{h\neq0}
    \frac{\|f(\cdot+h)+f(\cdot-h)-2f(\cdot)\|_\infty}{|h|}
    <\infty.
\]
Replacing $|h|$ in the denominator by $|h|^\beta$ gives a
description of spatial regularity throughout the range
$0<\beta<2$. A second approach, developed by Taibleson
\cite{Taibleson1964} and presented in
\cite[Chapter~V]{Stein1970}, uses derivatives of the Poisson
integral. For the classical heat semigroup $H_t=e^{t\Delta}$,
the corresponding regularity condition is
\[
    \sup_{t>0}t^{1-\beta/2}\|\partial_tH_tf\|_\infty<\infty.
\]

In this paper we study Lipschitz--Zygmund spaces associated with
Schr\"odinger operators. Adapted H\"older spaces have been used
to obtain regularity estimates for the harmonic oscillator
\cite{StingaTorreaHermite} and for Schr\"odinger operators with
reverse H\"older potentials \cite{MaStingaTorreaZhang2012}.
The result most closely related to ours is due to
de Le\'on-Contreras and Torrea \cite{DeLeonContrerasTorrea}.
For $L=-\Delta+V$ on $\mathbb R^n$, $n\geq3$, they compared
classical second differences with time derivatives of $e^{-tL}$,
under the common size condition $\rho^{-\beta}f\in L^\infty$.
Here $\rho$ denotes the critical radius associated with $V$.
Assuming that $V\in RH^q$ for some $q>n/2$, they proved that
the two descriptions agree for $0<\beta\leq2-n/q$,
$\beta<2$. A related comparison for Dunkl--Schr\"odinger
operators was obtained in \cite{HejnaLipschitz}.

We ask for which nonnegative potentials on the real line the
two descriptions agree. The answer changes at the Zygmund
exponent. For $0<\beta\leq1$, local integrability of $V$ suffices.
For $1<\beta<2$, we give a necessary and sufficient condition
in terms of the integrals of $V$ over intervals of radius at most
$\rho(x)$. The necessity can already be recovered from a one-sided
estimate tested on $C_c^\infty(\mathbb R)$.

On the real line, function spaces associated with specific
Schr\"odinger operators have also been studied in the Besov
and Triebel--Lizorkin scales. \'Olafsson and Zheng
\cite{OlafssonZheng2006} considered the P\"oschl--Teller potential
and compared the associated spaces with classical ones.
For a barrier potential, Benedetto and Zheng
\cite{BenedettoZheng2010} developed the corresponding
Littlewood--Paley theory and Besov spaces.

\subsection{Main results}

Throughout the paper, $V\in L^1_{\mathrm{loc}}(\mathbb R)$ is
nonnegative and not identically zero. We consider the
Schr\"odinger operator
\[
    L=-\frac{d^2}{dx^2}+V
\]
associated with the closed quadratic form
\begin{equation}\label{eq:form-definition}
    Q(f,f)=\int_{\mathbb R}|f'(x)|^2\,dx
           +\int_{\mathbb R}V(x)|f(x)|^2\,dx,
    \qquad
    D(Q)=\left\{f\in W^{1,2}(\mathbb R):
        \int_{\mathbb R}V(x)|f(x)|^2\,dx<\infty\right\}.
\end{equation}
Here $W^{1,2}(\mathbb R)$ consists of all $f\in L^2(\mathbb R)$
whose distributional derivative belongs to $L^2(\mathbb R)$.
We write $K_t=e^{-tL}$ for the associated heat semigroup and
$k_t(x,y)$ for its integral kernel.

For $x\in\mathbb R$, set
\begin{equation}\label{eq:critical-radius}
    \rho(x)=\sup\left\{r>0:
        r\int_{x-r}^{x+r}V(y)\,dy\leq1\right\}.
\end{equation}
This is the one-dimensional form of the critical radius used in
the theory of Schr\"odinger operators, cf.~\cite{Shen1995}.
By Lemma~\ref{lem:critical-radius}, $0<\rho(x)<\infty$ and
\[
    \rho(x)\int_{x-\rho(x)}^{x+\rho(x)}V(y)\,dy=1,
    \qquad x\in\mathbb R.
\]

Let $0<\beta<2$. For a measurable function $f$ on $\mathbb R$,
define
\begin{equation}\label{eq:weighted-size}
    M_\beta(f)=\|\rho^{-\beta}f\|_{L^\infty(\mathbb R)}
\end{equation}
and
\begin{equation}\label{eq:zygmund-seminorm}
    Z_\beta(f)=\sup_{h\neq0}
    \frac{\|f(\cdot+h)+f(\cdot-h)-2f(\cdot)\|_{L^\infty(\mathbb R)}}
         {|h|^\beta}.
\end{equation}
We denote by $\Lambda_\rho^\beta(\mathbb R)$ the space of
functions for which
\[
    \|f\|_{\Lambda_\rho^\beta}:=M_\beta(f)+Z_\beta(f)<\infty.
\]
If $M_\beta(f)<\infty$, then
\[
    K_tf(x)=\int_{\mathbb R}k_t(x,y)f(y)\,dy
\]
is absolutely convergent for every $t>0$ and $x\in\mathbb R$,
by Lemma~\ref{lem:semigroups-critical-growth}. We set
\begin{equation}\label{eq:heat-seminorm}
    S_\beta(f)=\sup_{t>0}t^{1-\beta/2}
        \|\partial_tK_tf\|_{L^\infty(\mathbb R)}
\end{equation}
and denote by $\Lambda_L^\beta(\mathbb R)$ the space of functions
for which
\[
    \|f\|_{\Lambda_L^\beta}:=M_\beta(f)+S_\beta(f)<\infty.
\]
In both spaces, functions are identified up to equality almost
everywhere.

\begin{theorem}\label{thm:universal-characterization}
Let $0<\beta\leq1$. Then
\[
    \Lambda_\rho^\beta(\mathbb R)=\Lambda_L^\beta(\mathbb R).
\]
Moreover, there is a constant $C=C_\beta\geq1$, independent of
$V$, such that
\begin{equation}\label{eq:universal-characterization}
    C^{-1}\|f\|_{\Lambda_\rho^\beta}
    \leq\|f\|_{\Lambda_L^\beta}
    \leq C\|f\|_{\Lambda_\rho^\beta}
\end{equation}
for every $f\in\Lambda_\rho^\beta(\mathbb R)$.
\end{theorem}

Thus the classical Zygmund condition at $\beta=1$ admits a heat
semigroup characterization uniform in $V$. Above this exponent,
the answer depends on how the integral of $V$ over a critical
interval is distributed among smaller intervals. For
$1\leq\delta\leq2$, we say that $V$ satisfies~\eqref{eq:local-growth}
if there is a constant $C_M>0$ such that
\begin{equation}\tag{$M_\delta$}\label{eq:local-growth}
    \int_{x-r}^{x+r}V(y)\,dy
    \leq \frac{C_M}{r}\left(\frac r{\rho(x)}\right)^\delta,
    \qquad x\in\mathbb R,\quad 0<r\leq\rho(x).
\end{equation}
For $\delta=1$, the right-hand side is $C_M/\rho(x)$, so
\eqref{eq:critical-normalization} gives $(M_1)$ with $C_M=1$.
For $\delta>1$, condition \eqref{eq:local-growth} requires,
in addition, decay of order $(r/\rho(x))^{\delta-1}$ relative
to the integral over the critical interval.

\begin{theorem}\label{thm:potential-characterization}
Let $1<\beta<2$. The following conditions are equivalent.
\begin{enumerate}
    \item[\textup{(i)}] The potential $V$ satisfies $(M_\beta)$.
    \item[\textup{(ii)}] We have
    \[
        \Lambda_\rho^\beta(\mathbb R)=\Lambda_L^\beta(\mathbb R)
    \]
    with equivalent norms.
    \item[\textup{(iii)}] There is a constant $C>0$ such that
    \begin{equation}\label{eq:smooth-testing}
        S_\beta(f)\leq C\bigl(M_\beta(f)+Z_\beta(f)\bigr)
    \end{equation}
    for every $f\in C_c^\infty(\mathbb R)$.
\end{enumerate}
\end{theorem}

\begin{corollary}\label{cor:local-growth-characterization}
Assume that $V$ satisfies \eqref{eq:local-growth} for some
$1\leq\delta\leq2$. Let $0<\beta<2$ and $\beta\leq\delta$.
Then
\[
    \Lambda_\rho^\beta(\mathbb R)=\Lambda_L^\beta(\mathbb R).
\]
Moreover, there is a constant $C=C_{\beta,\delta,C_M}\geq1$
such that
\begin{equation}\label{eq:local-growth-characterization}
    C^{-1}\|f\|_{\Lambda_\rho^\beta}
    \leq\|f\|_{\Lambda_L^\beta}
    \leq C\|f\|_{\Lambda_\rho^\beta}
\end{equation}
for every $f\in\Lambda_\rho^\beta(\mathbb R)$.
\end{corollary}

\subsection{Examples and sharpness}

For compactly supported potentials, the range of regularity can
be read directly from the integrals of $V$ over short intervals.
Indeed, by Lemma~\ref{lem:compact-potential}, for
$1\leq\delta\leq2$, condition~\eqref{eq:local-growth} is equivalent to
\[
    \sup_{x\in\mathbb R}\sup_{0<r\leq1}
    r^{1-\delta}\int_{x-r}^{x+r}V(y)\,dy<\infty.
\]
At $\delta=2$, this is equivalent to $V\in L^\infty(\mathbb R)$
by the Lebesgue differentiation theorem. Thus every bounded
compactly supported potential gives
\[
    \Lambda_\rho^\beta(\mathbb R)=\Lambda_L^\beta(\mathbb R),
    \qquad 0<\beta<2,
\]
with equivalent norms. This applies, for instance, to
$V=\mathbf1_E$ for every bounded measurable set $E$ of positive
measure. By the same lemma, every nonzero compactly supported
potential lies outside all global reverse H\"older classes
$RH^q(\mathbb R)$, $q>1$.

Within the same class of compactly supported potentials, every
$\beta_0\in(1,2)$ can occur as the exact upper endpoint of the
characterization. For $0<a<1$, set
\begin{equation}\label{eq:power-potential}
    V_a(x)=|x|^{-a}\mathbf1_{\{0<|x|<1\}}(x),
    \qquad L_a=-\frac{d^2}{dx^2}+V_a
\end{equation}
with $V_a(0)=0$. The exponent $2-a$ is already visible in the identity
\[
    r\int_{-r}^r V_a(y)\,dy=\frac{2}{1-a}r^{2-a},
    \qquad 0<r\leq1.
\]
The next theorem also gives the exact small-time behavior of the
semigroup at the singularity. We write $K_t^{(a)}=e^{-tL_a}$
and use $\rho_a$, $M_{\beta,a}$, and $S_{\beta,a}$ for the
quantities in \eqref{eq:critical-radius}, \eqref{eq:weighted-size},
and \eqref{eq:heat-seminorm} associated with $V_a$.

\begin{theorem}\label{thm:power-sharpness}
Let $0<a<1$. Then $V_a$ satisfies $(M_{2-a})$ and
\[
    V_a\notin RH^q(\mathbb R)
    \qquad\text{for every }q>1.
\]
For $0<\beta\leq2-a$, we have
\[
    \Lambda_{\rho_a}^\beta(\mathbb R)=\Lambda_{L_a}^\beta(\mathbb R)
\]
with equivalent norms, with constants depending only on $a$ and
$\beta$. If $2-a<\beta<2$, then
\[
    \mathbf1\in\Lambda_{\rho_a}^\beta(\mathbb R)
        \setminus\Lambda_{L_a}^\beta(\mathbb R).
\]
Moreover,
\begin{equation}\label{eq:power-mass-asymptotic}
    \lim_{t\to0^+}t^{a/2-1}\bigl(1-K_t^{(a)}\mathbf1(0)\bigr)
    =\frac{2^{-a}\Gamma((1-a)/2)}{\sqrt{\pi}(1-a/2)}.
\end{equation}
\end{theorem}

We leave two further examples to the reader. The potential
\[
    V(x)=\log(e/|x|)\mathbf1_{\{0<|x|<1\}}(x)
\]
for $x \neq 0$ and $V(0)=0$ satisfies~\eqref{eq:local-growth} for every $1\leq\delta<2$ and fails
$(M_2)$. Thus an unbounded potential can give the full range
$0<\beta<2$. For the periodic potential
\[
    V(x)=1+\operatorname{dist}(x,\mathbb Z)^{-a},
    \qquad x\notin\mathbb Z,\quad 0<a<1,
\]
and $V(x)=1$ for $x \in \mathbb{Z}$ one has $\rho(x)\simeq1$, and $(M_\delta)$ holds precisely for
$1\leq\delta\leq2-a$. 

Another class for which the full range $0<\beta<2$ is available
consists of nonzero polynomials $V=P$ that are nonnegative on
$\mathbb R$. Indeed, if $P$ has degree at most $m$, then for
every bounded interval $I$,
\[
    \sup_{y\in I}P(y)\leq\frac{C_m}{|I|}\int_I P(y)\,dy.
\]
This follows by rescaling $I$ to $(-1,1)$ and using the
equivalence of the $L^\infty$ and $L^1$ norms on the space of
polynomials of degree at most $m$. The displayed inequality is
the reverse H\"older condition $RH^\infty$.

More generally, suppose that $V\in RH^q(\mathbb R)$ for some
$1<q<\infty$, that is,
\[
    \left(\frac1{|I|}\int_I V(y)^q\,dy\right)^{1/q}
    \leq\frac{C_{RH}}{|I|}\int_I V(y)\,dy
\]
for every bounded interval $I$. Fix $x\in\mathbb R$, set
$R=\rho(x)$, and write $I_r=(x-r,x+r)$. For $0<r\leq R$,
H\"older's inequality on $I_r$ and the reverse H\"older
inequality on $I_R$ give
\[
    \int_{I_r}V(y)\,dy
    \leq |I_r|^{1-1/q}\left(\int_{I_R}V(y)^q\,dy\right)^{1/q}
    \leq C_{RH}\left(\frac rR\right)^{1-1/q}\int_{I_R}V(y)\,dy.
\]
Since $R\int_{I_R}V(y)\,dy=1$ by \eqref{eq:critical-normalization},
we obtain
\[
    r\int_{I_r}V(y)\,dy
    \leq C_{RH}\left(\frac rR\right)^{2-1/q}.
\]
Thus $V$ satisfies $(M_{2-1/q})$, and
Corollary~\ref{cor:local-growth-characterization} gives the range
$0<\beta\leq2-1/q$. This recovers in dimension one the exponent
corresponding to $2-n/q$ in \cite{DeLeonContrerasTorrea}.
For $V\in RH^\infty$, the estimate
$\int_{I_r}V\leq |I_r|\|V\|_{L^\infty(I_R)}$ gives $(M_2)$.
In particular, for polynomial potentials of degree at most $m$,
the equivalence constants depend only on $\beta$ and $m$.

Finally, smoothness of $V$ alone gives no improvement over
Theorem~\ref{thm:universal-characterization}. Even when
$\rho(x)\simeq1$, a smooth potential can concentrate a fixed
amount of its integral on intervals of arbitrarily small length.
The following example gives failure for all $1<\beta<2$
simultaneously.

\begin{corollary}\label{cor:smooth-potential-sharpness}
There exists $V\in C^\infty(\mathbb R)$ with $V\geq1$ and
$\rho(x)\simeq1$ uniformly in $x\in\mathbb R$ such that, for
$L=-d^2/dx^2+V$, the following assertions hold.
\begin{enumerate}
    \item[\textup{(i)}] For every $0<\beta\leq1$,
    \[
        \Lambda_\rho^\beta(\mathbb R)=\Lambda_L^\beta(\mathbb R)
    \]
    with equivalent norms.
    \item[\textup{(ii)}] For every $1<\beta<2$,
    \[
        \mathbf1\in\Lambda_\rho^\beta(\mathbb R)
                  \setminus\Lambda_L^\beta(\mathbb R).
    \]
\end{enumerate}
\end{corollary}

\subsection{Method of proof}

Our use of intervals adapted to the potential is inspired by
the theory of Schr\"odinger Hardy spaces. Dziuba\'nski and
Zienkiewicz \cite{DziubanskiZienkiewicz1999} used local scales
determined by $V$ in their atomic characterization under a
reverse H\"older assumption. On the real line, Czaja and
Zienkiewicz \cite{CzajaZienkiewicz2008} obtained an atomic
characterization for nonnegative locally integrable potentials
by choosing a suitable family of intervals. In the present
setting, the critical interval determines the size condition
on $f$, while the integrals of $V$ over its subintervals
determine the admissible orders of regularity.

The connection with the heat semigroup is expressed by the
following two bounds. By \eqref{eq:mass-loss-lower-bound} and
\eqref{eq:universal-mass-loss}, there are absolute constants
$c,C>0$ and $0<\eta<1$ such that
\[
    c\,r\int_{x-r}^{x+r}V(y)\,dy
    \leq 1-K_{r^2}\mathbf1(x)
    \leq C\frac r{\rho(x)},
    \qquad x\in\mathbb R,\quad 0<r\leq\eta\rho(x).
\]
The power on the right comes from the one-dimensional heat
kernel. Indeed, for $I=(x-\rho(x),x+\rho(x))$,
\[
    \int_0^{r^2}\int_I h_s(x-y)V(y)\,dy\,ds
    \leq\int_0^{r^2}\frac{ds}{\sqrt{4\pi s}}\int_I V(y)\,dy
    =\frac{r}{\sqrt{\pi}\,\rho(x)}.
\]
Under~\eqref{eq:local-growth}, keeping the spatial decay of $h_s$ improves
the upper bound for $1-K_{r^2}\mathbf1(x)$ to
$C(r/\rho(x))^\delta$.

For the necessity in Theorem~\ref{thm:potential-characterization},
we test \eqref{eq:smooth-testing} on a smooth cutoff $f_x$
supported in the critical interval, with
$0\leq f_x\leq\rho(x)^\beta$, $f_x(x)=\rho(x)^\beta$, and
$M_\beta(f_x)+Z_\beta(f_x)\leq C_\beta$. By positivity of $K_t$
and Lemma~\ref{lem:semigroup-differences},
\[
    \rho(x)^\beta\bigl(1-K_{r^2}\mathbf1(x)\bigr)
    \leq f_x(x)-K_{r^2}f_x(x)
    \leq C r^\beta.
\]
The lower bound in \eqref{eq:mass-loss-lower-bound}
now gives $(M_\beta)$ for $0<r\leq\eta\rho(x)$. For the remaining radii
$\eta\rho(x)<r\leq\rho(x)$, the same condition follows from
\eqref{eq:critical-normalization}.

\section{The radius \texorpdfstring{$\rho(x)$}{rho(x)} and basic semigroup estimates}
\label{sec:preliminaries}

Throughout this section we assume that $V\geq0$,
$V\in L^1_{\mathrm{loc}}(\mathbb R)$, and $V$ is not identically
zero. We first collect some properties of the radius $\rho(x)$ defined in~\eqref{eq:critical-radius}. We then recall
the kernel estimates for the semigroup $K_t$ and explain its
action on functions satisfying the weighted size condition.

\begin{lemma}\label{lem:critical-radius}
The function $\rho$ has the following properties.
\begin{enumerate}
    \item[\textup{(i)}] For every $x\in\mathbb R$,
    $0<\rho(x)<\infty$ and
    \begin{equation}\label{eq:critical-normalization}
        \rho(x)\int_{x-\rho(x)}^{x+\rho(x)}V(y)\,dy=1.
    \end{equation}

    \item[\textup{(ii)}] The function $\rho$ satisfies:
    \begin{equation}\label{eq:critical-lipschitz}
        |\rho(x)-\rho(y)|\leq |x-y|,
        \qquad x,y\in\mathbb R.
    \end{equation}
    In particular, taking $y=0$ gives
    \begin{equation}\label{eq:critical-linear-growth}
        \rho(x)\leq \rho(0)+|x|,
        \qquad x\in\mathbb R.
    \end{equation}

    \item[\textup{(iii)}] If $0<\theta<1$ and
    $|x-y|\leq\theta\rho(x)$, then
    \begin{equation}\label{eq:critical-local-comparison}
        (1-\theta)\rho(x)\leq\rho(y)\leq(1+\theta)\rho(x).
    \end{equation}

    \item[\textup{(iv)}] For every nonempty compact set
    $K\subset\mathbb R$,
    \[
        0<\min_{x\in K}\rho(x)
        \leq\max_{x\in K}\rho(x)<\infty.
    \]
\end{enumerate}
\end{lemma}

\begin{proof}We prove the assertions in order.

\medskip
\noindent\textbf{Proof of (i).}
Fix $x\in\mathbb R$ and set
\[
    F_x(r)=r\int_{x-r}^{x+r}V(y)\,dy,
    \qquad r>0.
\]
Since $V$ is locally integrable, $F_x$ is continuous and
$\lim_{r\to0^+}F_x(r)=0$. Moreover, $V\geq0$ and $V$ is not
identically zero, so there is $r_0>0$ such that
\[
    c_x:=\int_{x-r_0}^{x+r_0}V(y)\,dy>0.
\]
For $r\geq r_0$ we have $F_x(r)\geq c_xr$. Hence
$\lim_{r\to\infty}F_x(r)=\infty$.

Note that, for $0<r<s$,
$
    F_x(s)\geq \frac{s}{r}F_x(r)
$.
It follows that there is a unique $R>0$ such that $F_x(R)=1$,
and
\[
    F_x(r)\leq1 \quad\Longleftrightarrow\quad r\leq R.
\]
By the definition of $\rho$, we have $\rho(x)=R$.
This proves~\eqref{eq:critical-normalization} and
$0<\rho(x)<\infty$.

\medskip
\noindent\textbf{Proof of (ii).}
We now prove~\eqref{eq:critical-lipschitz}. Fix $x,y\in\mathbb R$.
If $|x-y|<\rho(x)$, then
\[
    \bigl(y-(\rho(x)-|x-y|),\,y+(\rho(x)-|x-y|)\bigr)
    \subseteq (x-\rho(x),x+\rho(x)).
\]
Consequently, by~\eqref{eq:critical-normalization},
\begin{align*}
    (\rho(x)-|x-y|)
    \int_{y-(\rho(x)-|x-y|)}^{y+(\rho(x)-|x-y|)}V(z)\,dz
    &\leq (\rho(x)-|x-y|)
          \int_{x-\rho(x)}^{x+\rho(x)}V(z)\,dz=\frac{\rho(x)-|x-y|}{\rho(x)}\leq1.
\end{align*}
Thus $\rho(y)\geq \rho(x)-|x-y|$. The same inequality holds when
$|x-y|\geq \rho(x)$, since $\rho(y)>0$. We have therefore obtained
\[
    \rho(x)-\rho(y)\leq |x-y|.
\]
Interchanging $x$ and $y$ gives~\eqref{eq:critical-lipschitz}.

\medskip
\noindent\textbf{Proof of (iii) and (iv).}
Estimate~\eqref{eq:critical-local-comparison} follows directly
from~\eqref{eq:critical-lipschitz}. Since $\rho$ is continuous and strictly positive, it is bounded
above and bounded away from zero on compact sets.
\end{proof}

We next collect the kernel estimates that will be used below.
Recall that
\begin{equation}\label{eq:heat}
    h_t(x-y)=\frac{1}{\sqrt{4\pi t}}
    \exp\left(-\frac{|x-y|^2}{4t}\right)
\end{equation}
is the kernel of the classical heat semigroup.

\begin{lemma}\label{lem:heat-kernel-estimates}
The semigroup $K_t=e^{-tL}$ admits a continuous,
symmetric kernel $k_t(x,y)$ satisfying
\begin{equation}\label{eq:heat-kernel-domination}
    0\leq k_t(x,y)\leq h_t(x-y),
    \qquad t>0,\quad x,y\in\mathbb R.
\end{equation}
For every integer $m\geq1$ there are constants $C_m,c_m>0$,
depending only on $m$, such that
\begin{equation}\label{eq:heat-kernel-time-derivatives}
    |\partial_t^m k_t(x,y)|
    \leq C_m t^{-m-1/2}
    \exp\left(-c_m\frac{|x-y|^2}{t}\right),
    \qquad t>0,\quad x,y\in\mathbb R.
\end{equation}
In particular,
\begin{equation}\label{eq:heat-kernel-derivative-integral}
    \sup_{x\in\mathbb R}
    \int_{\mathbb R}|\partial_t^m k_t(x,y)|\,dy
    \leq C_m t^{-m}.
\end{equation}
All the constants are independent of $V$.
\end{lemma}

\begin{proof}
By \cite[(2.1) and (3.1)]{DuongOuhabazYan2006}, with $n=1$
and zero magnetic potential, estimates
\eqref{eq:heat-kernel-domination} and
\eqref{eq:heat-kernel-time-derivatives} hold for every $t>0$
and almost every $(x,y)\in\mathbb R^2$. Here $k_t\geq0$ since $K_t$ preserves positivity.
Self-adjointness gives
$k_t(x,y)=\overline{k_t(y,x)}$ almost everywhere.
Since $k_t$ is real-valued, we obtain
$k_t(x,y)=k_t(y,x)$ almost everywhere. The constants
in \eqref{eq:heat-kernel-time-derivatives} depend only on $m$
and the constants in \eqref{eq:heat-kernel-domination},
and hence are independent of $V$.

For completeness, we give the standard argument that yields
representatives of $k_t$ and its time derivatives continuous
in $(x,y)$. This allows us to use the estimates~\eqref{eq:heat-kernel-domination} and~\eqref{eq:heat-kernel-time-derivatives} at every
pair of points $x,y\in\mathbb R$. Fix $s>0$.
For $f\in L^2(\mathbb R)$, the definition of the form~\eqref{eq:form-definition}
and the spectral theorem give
\begin{equation}\label{eq:K_s_prim}
    \|(K_sf)'\|_2
    \leq \|L^{1/2}K_sf\|_2
    \leq \sup_{\lambda\geq0}
        \bigl(\lambda^{1/2}e^{-s\lambda}\bigr)\|f\|_2
    =(2es)^{-1/2}\|f\|_2.
\end{equation}
Since $K_sf\in W^{1,2}(\mathbb R)$, Theorem~8.2
in~\cite{Brezis2011} gives a locally absolutely continuous
representative, which we also denote by $K_sf$. Since $K_sf\in L^2(\mathbb R)$, there is a
sequence $a_n\to-\infty$ such that $K_sf(a_n)\to0$.
Since $K_sf$ is locally absolutely continuous, so is
$|K_sf|^2$, and
\[
    \frac{d}{dy}|K_sf(y)|^2
    =2\operatorname{Re}\bigl(
        (K_sf)'(y)\overline{K_sf(y)}\bigr)
    \quad\text{for almost every }y\in\mathbb R.
\]
Hence, for every $x\in\mathbb R$,
\[
    |K_sf(x)|^2-|K_sf(a_n)|^2
    =2\operatorname{Re}\int_{a_n}^x
    (K_sf)'(y)\overline{K_sf(y)}\,dy.
\]
Since $K_sf,(K_sf)'\in L^2(\mathbb R)$, the integrand $ (K_sf)'(y)\overline{K_sf(y)}$ belongs to
$L^1(\mathbb R)$. Letting $n\to\infty$ and applying the
Cauchy--Schwarz inequality, we obtain
\[
    |K_sf(x)|^2
    \leq 2\int_{-\infty}^x |(K_sf)'(y)|\,|K_sf(y)|\,dy
    \leq 2\|(K_sf)'\|_2\|K_sf\|_2.
\]
Consequently, by $\|K_sf\|_2\leq\|f\|_2$ and~\eqref{eq:K_s_prim},
\[
    \|K_sf\|_\infty^2
    \leq 2\|(K_sf)'\|_2\|K_sf\|_2
    \leq 2(2es)^{-1/2}\|f\|_2^2.
\]
For $x<x'$, we have
\begin{equation}\label{eq:k_s_s_prim}
\begin{split}
    |K_sf(x')-K_sf(x)|
    &=\left|\int_x^{x'}(K_sf)'(y)\,dy\right|\leq |x'-x|^{1/2}
    \left(\int_x^{x'}|(K_sf)'(y)|^2\,dy\right)^{1/2}\\
    &\leq  (2es)^{-1/2}|x-x'|^{1/2}\|f\|_2.
    \end{split}
\end{equation}
By symmetry, the same bound holds for all $x,x'\in\mathbb R$. For each $x\in\mathbb R$, the map
\[
    L^2(\mathbb R)\ni f\longmapsto K_sf(x)
\]
is linear and bounded, since
\[
    |K_sf(x)|\leq \|K_sf\|_\infty
    \leq Cs^{-1/4}\|f\|_2.
\]
Here $K_sf(x)$ is evaluated using the continuous
representative chosen above. By the Riesz representation
theorem, there is a unique $q_{s,x}\in L^2(\mathbb R)$ such that
\[
    K_sf(x)=\langle f,q_{s,x}\rangle,
    \qquad f\in L^2(\mathbb R),
\]
where the inner product is linear in the first variable.

For $x,x'\in\mathbb R$,~\eqref{eq:k_s_s_prim} gives
\begin{align*}
    |\langle f,q_{s,x}-q_{s,x'}\rangle|
    &=|K_sf(x)-K_sf(x')|\leq Cs^{-1/2}|x-x'|^{1/2}\|f\|_2.
\end{align*}
Taking the supremum over $\|f\|_2\leq1$, we obtain
\begin{equation}\label{eq:riesz-vector-continuity}
    \|q_{s,x}-q_{s,x'}\|_2
    =\sup_{\|f\|_2\leq1}
        |\langle f,q_{s,x}-q_{s,x'}\rangle|
    \leq Cs^{-1/2}|x-x'|^{1/2}.
\end{equation}
In particular, $x\mapsto q_{s,x}$ is continuous
as a map from $\mathbb R$ into $L^2(\mathbb R)$.

For $t>2s$, the identity $K_t=K_sK_{t-2s}K_s$ gives
the kernel
\[
    k_t(x,y)=\langle K_{t-2s}q_{s,y},q_{s,x}\rangle.
\]
Different choices of $s$ give continuous kernels
representing the same operator, so they agree everywhere. Keeping $s$ fixed and differentiating in $t$, we obtain
\begin{equation}\label{eq:kernel-derivative-representation}
    \partial_t^m k_t(x,y)
    =\bigl\langle (-L)^mK_{t-2s}q_{s,y},q_{s,x}\bigr\rangle,
    \qquad m\geq0.
\end{equation}
Indeed, by the spectral theorem, $u\mapsto K_u$ is differentiable
to every order in the operator norm for $u>0$.
By \eqref{eq:riesz-vector-continuity}, $x\mapsto q_{s,x}$ is
continuous in $L^2$. Since $(-L)^mK_{t-2s}$ is bounded on $L^2$,
\eqref{eq:kernel-derivative-representation} shows that
$\partial_t^m k_t(x,y)$ is continuous in $(x,y)$ for every $m\geq0$.
Consequently, \eqref{eq:heat-kernel-domination} and
\eqref{eq:heat-kernel-time-derivatives}, as well as the symmetry
of $k_t$, hold for all $x,y\in\mathbb R$. The semigroup identity for the kernels holds everywhere:
both sides are continuous in $(x,y)$ by the Gaussian
bounds and dominated convergence, and they agree
almost everywhere.

Finally, by \eqref{eq:heat-kernel-time-derivatives},
\[
    \int_{\mathbb R}|\partial_t^m k_t(x,y)|\,dy
    \leq C_m t^{-m-1/2}
    \int_{\mathbb R}e^{-c_m|x-y|^2/t}\,dy
    = C_m t^{-m}\int_{\mathbb R}e^{-c_m u^2}\,du,
\]
which proves \eqref{eq:heat-kernel-derivative-integral}.
\end{proof}

The weighted size condition allows functions which need not
belong to $L^\infty(\mathbb R)$. However, since
$\rho(x)\leq\rho(0)+|x|$, these functions have at most
polynomial growth. The Gaussian decay of the heat kernels
and their time derivatives therefore makes it natural
to consider both semigroups on this class. The following
lemma justifies this and gives the corresponding estimates.

\begin{lemma}\label{lem:semigroups-critical-growth}
Let $0<\beta<2$ and let $f$ be measurable with $M_\beta(f)<\infty$ (recall that $M_\beta(f)$ is defined in~\eqref{eq:weighted-size}).
Let $T_t=K_t$ or $T_t=H_t$, and denote its kernel by $p_t(x,y)$.
\begin{enumerate}
    \item[\textup{(i)}] We have $f\in L^\infty_{\mathrm{loc}}(\mathbb R)$
    and
    \begin{equation}\label{eq:critical-polynomial-growth}
        |f(y)|\leq M_\beta(f)(\rho(0)+|y|)^\beta
        \qquad\text{for almost every }y\in\mathbb R.
    \end{equation}

    \item[\textup{(ii)}] For every $x\in\mathbb R$, the function
    $t\mapsto T_tf(x)$ is smooth on $(0,\infty)$. For every
    integer $m\geq0$ and every $t>0$,
    \begin{equation}\label{eq:semigroup-critical-growth}
    \begin{split}
        \partial_t^m T_tf(x)
        &=\int_{\mathbb R}\partial_t^m p_t(x,y)f(y)\,dy,\\
        \int_{\mathbb R}|\partial_t^m p_t(x,y)f(y)|\,dy
        &\leq C_{\beta,m}M_\beta(f)t^{-m}
              \bigl(\rho(x)^\beta+t^{\beta/2}\bigr),
    \end{split}
    \end{equation}
    where $C_{\beta,m}$ depends only on $\beta$ and $m$.

    \item[\textup{(iii)}] For every $x\in\mathbb R$ and $s,t>0$,
    \begin{equation}\label{eq:semigroup-growth-identity}
        T_s(T_tf)(x)=T_{s+t}f(x).
    \end{equation}

    \item[\textup{(iv)}] For every $x\in\mathbb R$,
    \begin{equation}\label{eq:large-time-derivative-limit}
        \lim_{t\to\infty}\partial_t T_tf(x)=0.
    \end{equation}

        \item[\textup{(v)}] For every $t>0$, the function
    \[
        x\longmapsto K_t\mathbf1(x)
        =\int_{\mathbb R}k_t(x,y)\,dy
    \]
    is continuous on $\mathbb R$.
\end{enumerate}
\end{lemma}

\begin{proof}
We prove the assertions in order.

\medskip
\noindent\textbf{Proof of (i).}
By the definition of $M_\beta(f)$ and~\eqref{eq:critical-lipschitz},
for every $x\in\mathbb R$ and almost every $y\in\mathbb R$,
\begin{equation}\label{eq:critical-growth-centered}
\begin{split}
    |f(y)|
    &\leq M_\beta(f)\rho(y)^\beta
     \leq M_\beta(f)\bigl(\rho(x)+|x-y|\bigr)^\beta\leq C_\beta M_\beta(f)
          \bigl(\rho(x)^\beta+|x-y|^\beta\bigr).
\end{split}
\end{equation}
Taking $x=0$ gives
\eqref{eq:critical-polynomial-growth}, and hence
$f\in L^\infty_{\mathrm{loc}}(\mathbb R)$.

\medskip
\noindent\textbf{Proof of (ii).}
By~\eqref{eq:heat-kernel-domination},
\eqref{eq:heat-kernel-time-derivatives}, and~\eqref{eq:heat},
both kernels satisfy
\[
    |\partial_t^m p_t(x,y)|
    \leq C_m t^{-m-1/2}e^{-c_m|x-y|^2/t},
    \qquad m\geq0.
\]
Using~\eqref{eq:critical-growth-centered} and substituting
$y=x+\sqrt{t}\,u$, we obtain
\begin{align*}
    \int_{\mathbb R}|\partial_t^m p_t(x,y)f(y)|\,dy
    &\leq C_{\beta,m}M_\beta(f)t^{-m}
       \int_{\mathbb R}e^{-c_m u^2}
       \bigl(\rho(x)^\beta+t^{\beta/2}|u|^\beta\bigr)\,du\\
    &\leq C_{\beta,m}M_\beta(f)t^{-m}
       \bigl(\rho(x)^\beta+t^{\beta/2}\bigr).
\end{align*}
For fixed $x\in\mathbb R$ and $0<a<b$, we also have
\[
    \sup_{a\leq t\leq b}|\partial_t^m p_t(x,y)f(y)|
    \leq C_{\beta,m,a}M_\beta(f)e^{-c_m|x-y|^2/b}
         \bigl(\rho(x)^\beta+|x-y|^\beta\bigr).
\]
The right-hand side is integrable in $y$ for every $m\geq0$.
Thus $t\mapsto T_tf(x)$ is smooth, and differentiation under
the integral gives~\eqref{eq:semigroup-critical-growth}.

\medskip
\noindent\textbf{Proof of (iii).}
Since $p_s,p_t\geq0$, Tonelli's theorem and the semigroup
identity for the kernels give
\[
    \int_{\mathbb R}\int_{\mathbb R}
    p_s(x,z)p_t(z,y)|f(y)|\,dy\,dz
    =\int_{\mathbb R}p_{s+t}(x,y)|f(y)|\,dy<\infty,
\]
where finiteness follows from~\eqref{eq:semigroup-critical-growth}
with $m=0$. Hence, by Fubini's theorem,
\[
    T_s(T_tf)(x)
    =\int_{\mathbb R}
      \left(\int_{\mathbb R}p_s(x,z)p_t(z,y)\,dz\right)f(y)\,dy
    =T_{s+t}f(x).
\]

\medskip
\noindent\textbf{Proof of (iv).}
By~\eqref{eq:semigroup-critical-growth} with $m=1$,
\[
    |\partial_t T_tf(x)|
    \leq C_\beta M_\beta(f)
         \left(\frac{\rho(x)^\beta}{t}+t^{\beta/2-1}\right).
\]
For fixed $x\in\mathbb R$, both terms tend to zero as
$t\to\infty$, since $\beta<2$. This proves
\eqref{eq:large-time-derivative-limit}.
\medskip

\noindent\textbf{Proof of (v).}
Fix $t>0$ and let $x_n\to x$. By
Lemma~\ref{lem:heat-kernel-estimates},
\[
    k_t(x_n,y)\longrightarrow k_t(x,y),
    \qquad y\in\mathbb R.
\]
For all sufficiently large $n$, we have $|x_n-x|\leq1$.
Since
\[
    |x-y|^2
    \leq 2|x_n-y|^2+2|x_n-x|^2,
\]
estimate~\eqref{eq:heat-kernel-domination} gives
\[
    0\leq k_t(x_n,y)
    \leq \frac{1}{\sqrt{4\pi t}}
         \exp\left(-\frac{|x_n-y|^2}{4t}\right)
    \leq \frac{e^{1/(4t)}}{\sqrt{4\pi t}}
         \exp\left(-\frac{|x-y|^2}{8t}\right).
\]
The last function is integrable in $y$ and independent of $n$.
Hence, by dominated convergence,
\[
    K_t\mathbf1(x_n)
    =\int_{\mathbb R}k_t(x_n,y)\,dy
    \longrightarrow
    \int_{\mathbb R}k_t(x,y)\,dy
    =K_t\mathbf1(x).
\]
This proves (v).
\end{proof}

\section{Estimates for \texorpdfstring{$1-K_t\mathbf{1}$}{1-Kt1}}
\label{sec:mass-loss}

In this section we estimate $1-K_t\mathbf{1}$ in terms
of $\sqrt{t}/\rho(x)$. Recall that $H_t\mathbf{1}=\mathbf{1}$.
Hence, by \eqref{eq:heat-kernel-domination}, for every $t>0$
and $x\in\mathbb R$,
\[
    0\leq 1-K_t\mathbf{1}(x)
    =\int_{\mathbb R}\bigl(h_t(x-y)-k_t(x,y)\bigr)\,dy
    \leq\int_{\mathbb R}h_t(x-y)\,dy=1.
\]

\subsection{A basic estimate on bounded intervals}

We estimate $1-K_t\mathbf1(x)$ using the Dirichlet heat
semigroup on a bounded interval $I=(a,b)$ containing $x$
and the restriction of $V$ to $I$. We denote this semigroup
by $H_t^I$. For $f\in L^2(I)$, the function
$u(t,y)=H_t^If(y)$ is the solution of the initial-boundary
value problem
\cite[Chapter 7]{Evans}:
\[
    \begin{cases}
        \partial_tu(t,y)=\partial_y^2u(t,y),
            &t>0,\quad a<y<b,\\
        u(t,a)=u(t,b)=0,
            &t>0,
    \end{cases}
    \qquad
    \lim_{t\downarrow0}\|u(t,\cdot)-f\|_{L^2(I)}=0.
\]
We shall use this semigroup with initial value
$\mathbf{1}_I(y)=1$ for $y\in I$. In particular, the function $v(t,y)=1-H_t^I\mathbf{1}_I(y)$
satisfies the heat equation on $I$ with
\[
    v(t,a)=v(t,b)=1 \quad (t>0),
    \qquad
    \lim_{t\downarrow0}\|v(t,\cdot)\|_{L^2(I)}=0.
\]

The following lemma bounds $1-K_t1(x)$ by the sum of two
terms. The first is $1-H_t^I1_I(x)$, while the second depends
only on the restriction of $V$ to $I$. We shall then take
$I=(x-\rho(x),x+\rho(x))$, for which
\[
    \int_I V(y)\,dy=\frac{1}{\rho(x)}.
\]

\begin{lemma}\label{lem:mass-localization}
Let $I=(a,b)$ be a bounded interval. For every $t>0$ and $x\in I$,
\begin{equation}\label{eq:mass-localization}
    0\leq 1-K_t\mathbf{1}(x)
    \leq 1-H_t^I\mathbf{1}_I(x)
    +\int_0^t\int_I h_s(x-y)V(y)\,dy\,ds.
\end{equation}
If $I=(x_0-R,x_0+R)$, then
\begin{equation}\label{eq:dirichlet-mass-loss}
    0\leq 1-H_t^I\mathbf{1}_I(x_0)
    \leq 2\operatorname{erfc}\left(\frac{R}{2\sqrt t}\right)
    \leq 2e^{-R^2/(4t)},
\end{equation}
where $\operatorname{erfc}(r)
=\frac{2}{\sqrt\pi}\int_r^\infty e^{-u^2}\,du$. Consequently,
\begin{equation}\label{eq:centered-mass-localization}
    1-K_t\mathbf{1}(x_0)
    \leq 2e^{-R^2/(4t)}
    +\int_0^t\int_{x_0-R}^{x_0+R}h_s(x_0-y)V(y)\,dy\,ds.
\end{equation}
\end{lemma}

\begin{proof}

\textbf{Step 1. Proof of \eqref{eq:mass-localization}.}
Fix $t>0$ and $x\in I$. Let $\mathbb P_x$ be Wiener measure on
the space of continuous paths $\omega\colon[0,t]\to\mathbb R$
starting at $x$, normalized so that
\begin{equation}\label{eq:wiener-heat-kernel}
    \int g(\omega(s))\,d\mathbb P_x(\omega)
    =\int_{\mathbb R}h_s(x-y)g(y)\,dy
\end{equation}
for every $0<s\leq t$ and every nonnegative Borel function $g$.

We choose a nonnegative Borel representative of $V$ and set
\[
    A_t(\omega)=\int_0^t V(\omega(s))\,ds.
\]
This integral is independent of the choice of representative
for $\mathbb P_x$-almost every $\omega$. Indeed, if two
representatives agree outside a Borel set $N$ of Lebesgue
measure zero, then Tonelli's theorem and
\eqref{eq:wiener-heat-kernel} give
\[
    \int\left(\int_0^t \mathbf1_N(\omega(s))\,ds\right)
        d\mathbb P_x(\omega)
    =\int_0^t\int_N h_s(x-y)\,dy\,ds=0.
\]
Thus, for $\mathbb P_x$-almost every path, the two representatives
agree at $\omega(s)$ for almost every $s\in[0,t]$.

By the classical Feynman--Kac formula
(see \cite{SimonSchrodingerSemigroups}), we have
\begin{equation}\label{eq:path_integral}
     1-K_t\mathbf1(x)
    =\int \bigl(1-e^{-A_t(\omega)}\bigr)\,d\mathbb P_x(\omega).
\end{equation}
Let
\[
    E_I=\{\omega:\omega(s)\in I \text{ for every }0\leq s\leq t\}.
\]
By the Feynman--Kac representation for the heat equation
with zero Dirichlet boundary conditions
\cite[Theorem~7.44, formula~(7.13)]{MortersPeres2010},
with time rescaled to match the generator $\Delta$
and initial function $\mathbf1_I$, we have
\begin{equation}\label{eq:H_I_t}
    H_t^I\mathbf1_I(x)
    =\int_{E_I}\mathbf1_I(\omega(t))\,d\mathbb P_x(\omega)
    =\mathbb P_x(E_I).
\end{equation}

On $E_I^c$ we have $0\leq 1-e^{-A_t(\omega)}\leq1$.
For $\omega\in E_I$, we have $\omega(s)\in I$ for every
$s\in[0,t]$, so
\[
    0\leq 1-e^{-A_t(\omega)}
    \leq A_t(\omega)
    =\int_0^t(V\mathbf1_I)(\omega(s))\,ds.
\]
Splitting the integral~\eqref{eq:path_integral} over $E_I^c$ and $E_I$, we obtain
\begin{align*}
    0\leq 1-K_t\mathbf1(x)
    &\leq \mathbb P_x(E_I^c)
       +\int_{E_I}\int_0^t
          (V\mathbf1_I)(\omega(s))\,ds\,d\mathbb P_x(\omega)\\
    &\leq 1-H_t^I\mathbf1_I(x)
       +\int_0^t\int
          (V\mathbf1_I)(\omega(s))\,d\mathbb P_x(\omega)\,ds\\
    &=1-H_t^I\mathbf1_I(x)
       +\int_0^t\int_I h_s(x-y)V(y)\,dy\,ds.
\end{align*}
In the second line we used~\eqref{eq:H_I_t}, $V\geq0$, and Tonelli's theorem,
and in the last line we applied \eqref{eq:wiener-heat-kernel}
with $g=V\mathbf1_I$. The last integral is finite, since
\[
    \int_0^t\int_I h_s(x-y)V(y)\,dy\,ds
    \leq \|V\|_{L^1(I)}\int_0^t\frac{ds}{\sqrt{4\pi s}}
    =\sqrt{\frac{t}{\pi}}\,\|V\|_{L^1(I)}.
\]
This proves \eqref{eq:mass-localization}. The one-dimensional assumption enters when we estimate the potential
term using only $\|V\|_{L^1(I)}$. 
In dimension $d\geq2$, the corresponding integral
$\int_0^t (4\pi s)^{-d/2}\,ds$ diverges at zero.

\textbf{Step 2. Proof of \eqref{eq:dirichlet-mass-loss}.}
Let $I=(x_0-R,x_0+R)$ and fix $t>0$. Under the Wiener measure
$\mathbb P_{x_0}$ used in Step~1, the process
\[
    B_s=\frac{\omega(s)-x_0}{\sqrt{2}},\qquad 0\leq s\leq t,
\]
is a standard Brownian motion starting at zero. Indeed, our heat
kernel $h_s$ has variance $2s$. Set $a=R/\sqrt{2}$. By~\eqref{eq:H_I_t},
\[
    1-H_t^I\mathbf1_I(x_0)
    =\mathbb P_{x_0}(E_I^c)
    =\mathbb P_{x_0}\left(\max_{0\leq s\leq t}|B_s|\geq a\right).
\]

By \cite[Theorem~2.21, p.~45]{MortersPeres2010},
$\max_{0\leq s\leq t}B_s$ has the same distribution as $|B_t|$.
Since $B$ and $-B$ have the same law, it follows that
\begin{align*}
    0\leq 1-H_t^I\mathbf1_I(x_0)
    &\leq 2\,\mathbb P_{x_0}\left(
        \max_{0\leq s\leq t}B_s\geq a\right)
     = 4\,\mathbb P_{x_0}(B_t\geq a)\\
    &=4\int_R^\infty h_t(z)\,dz
     =2\operatorname{erfc}\left(\frac{R}{2\sqrt t}\right),
\end{align*}
where we used that $\sqrt{2}B_t$ has density $h_t$.

Finally, for $r\geq0$,
\[
    \operatorname{erfc}(r)
    =\frac{2}{\sqrt\pi}\int_0^\infty e^{-(r+u)^2}\,du
    \leq e^{-r^2}\frac{2}{\sqrt\pi}\int_0^\infty e^{-u^2}\,du
    =e^{-r^2}.
\]
Taking $r=R/(2\sqrt t)$ proves \eqref{eq:dirichlet-mass-loss}.
\end{proof}

\subsection{The universal bound for \texorpdfstring
{$0\leq\delta\leq1$}{0 <= delta <= 1}}

Taking $I=(x-\rho(x),x+\rho(x))$ gives the bound with exponent
$\delta=1$, which implies the corresponding estimates for
$0\leq\delta<1$.

\begin{proposition}\label{prop:universal-mass-loss}
There is a constant $C>0$ such that, for every $t>0$ and
$x\in\mathbb R$,
\begin{equation}\label{eq:universal-mass-loss}
    0\leq 1-K_t\mathbf{1}(x)
    \leq C\min\left\{1,\frac{\sqrt{t}}{\rho(x)}\right\}.
\end{equation}
\end{proposition}

\begin{proof}
Fix $x\in\mathbb R$ and set $R=\rho(x)$.
By~\eqref{eq:centered-mass-localization},
\[
    1-K_t\mathbf{1}(x)
    \leq 2\exp\left(-\frac{R^2}{4t}\right)
    +\int_0^t\int_{x-R}^{x+R}h_s(x-y)V(y)\,dy\,ds.
\]
Using $h_s(x-y)\leq(4\pi s)^{-1/2}$ and
\eqref{eq:critical-normalization}, we obtain
\[
    \int_0^t\int_{x-R}^{x+R}h_s(x-y)V(y)\,dy\,ds
    \leq \left(\int_0^t\frac{ds}{\sqrt{4\pi s}}\right)
         \int_{x-R}^{x+R}V(y)\,dy
    =\frac{\sqrt{t}}{\sqrt{\pi}R}.
\]
If $0<t\leq R^2$, then
$
    \exp\left(-\frac{R^2}{4t}\right)
    \leq C\frac{\sqrt{t}}{R}
$.
Consequently,
\[
    1-K_t\mathbf{1}(x)\leq C\frac{\sqrt{t}}{R},
    \qquad 0<t\leq R^2.
\]
For $t>R^2$, we use $0\leq 1-K_t\mathbf{1}(x)\leq1$.
This proves~\eqref{eq:universal-mass-loss}.
\end{proof}

The next lemma shows that $K_tf$ recovers the initial value
$f$ almost everywhere as $t\downarrow0$. We will use this
convergence to estimate $K_tf-f$ by integrating
$\partial_tK_tf$ in time.

\begin{lemma}\label{lem:semigroup-initial-limit}
Let $0<\beta<2$ and let $f$ be measurable with $M_\beta(f)<\infty$.
Then
\begin{equation}\label{eq:semigroup-initial-limit}
    \lim_{t\to0^+}K_tf(x)=f(x)
\end{equation}
at every Lebesgue point $x$ of $f$.
\end{lemma}

\begin{proof}
Recall that by~\eqref{eq:heat-kernel-domination} we have
\[
    h_t(x-y)-k_t(x,y) \leq h_t(x-y),
    \qquad
    \int_{\mathbb R}(h_t(x-y)-k_t(x,y))\,dy=1-K_t\mathbf{1}(x).
\]
Hence, by~\eqref{eq:critical-growth-centered}
and~\eqref{eq:universal-mass-loss},
\begin{align*}
    |H_tf(x)-K_tf(x)|
    &\leq \int_{\mathbb R}(h_t(x-y)-k_t(x,y))|f(y)|\,dy\\
    &\leq C_\beta M_\beta(f)
    \left(
        \rho(x)^\beta\bigl(1-K_t\mathbf{1}(x)\bigr)
        +\int_{\mathbb R}h_t(x-y)|x-y|^\beta\,dy
    \right)\\
    &\leq C_\beta M_\beta(f)
    \left(
        \rho(x)^\beta
        \min\left\{1,\frac{\sqrt{t}}{\rho(x)}\right\}
        +t^{\beta/2}
    \right).
\end{align*}
For every fixed $x$, the last expression tends to zero
as $t\to0^+$.

Fix a Lebesgue point $x$ of $f$ and let $r>0$. Set
\[
    g(y)=f(y)\mathbf{1}_{(x-r,x+r)}(y).
\]
By~\eqref{eq:critical-polynomial-growth}, $g\in L^1(\mathbb R)$.
Since $x$ is a Lebesgue point of $g$,
\[
    H_tg(x)\longrightarrow g(x)=f(x)
    \qquad (t\downarrow0).
\]

To estimate $H_t(f-g)(x)$, observe that for $|x-y|\geq r$,
\[
    h_t(x-y)
    =\sqrt{2}\,e^{-|x-y|^2/(8t)}h_{2t}(x-y)
    \leq \sqrt{2}\,e^{-r^2/(8t)}h_{2t}(x-y).
\]
Hence, by~\eqref{eq:critical-growth-centered},
\begin{align*}
    &|H_t(f-g)(x)|
    \leq \int_{|x-y|\geq r}h_t(x-y)|f(y)|\,dy\\
    &\leq C_\beta M_\beta(f)e^{-r^2/(8t)}
       \int_{\mathbb R}h_{2t}(x-y)
       \bigl(\rho(x)^\beta+|x-y|^\beta\bigr)\,dy\\
    &\leq C_\beta M_\beta(f)e^{-r^2/(8t)}
       \bigl(\rho(x)^\beta+t^{\beta/2}\bigr)
       \longrightarrow 0
       \qquad (t\downarrow0).
\end{align*}
Thus $H_tf(x)\to f(x)$. Since $(H_t-K_t)f(x)\to0$,
we also have $K_tf(x)\to f(x)$, which proves
\eqref{eq:semigroup-initial-limit}.
\end{proof}

\subsection{A local growth criterion for \texorpdfstring
{$1\leq\delta\leq2$}{1 <= delta <= 2}}

We characterize the potentials $V$ for which
$1-K_t\mathbf{1}(x)\leq C(\sqrt{t}/\rho(x))^\delta$
whenever $0<t\leq\rho(x)^2$.

The exponent in~\eqref{eq:universal-mass-loss} can be improved
under the local growth condition~\eqref{eq:local-growth}.
We use the same localization argument, keeping the spatial
decay of the heat kernel.

\begin{proposition}\label{prop:improved-mass-loss}
Let $1\leq\delta\leq2$. Assume that there is a constant
$C_M>0$ such that
\begin{equation}\label{eq:local_growt_condition}
    \int_{x-r}^{x+r}V(y)\,dy
    \leq C_M\frac{1}{r}\frac{r^{\delta}}{\rho(x)^\delta},
    \qquad x\in\mathbb R,\quad 0<r\leq\rho(x).
\end{equation}
Then there is a constant $C>0$, depending only on
$\delta$ and $C_M$, such that
\begin{equation}\label{eq:improved-mass-loss}
    0\leq1-K_t\mathbf{1}(x)
    \leq C\min\left\{
        1,\left(\frac{\sqrt{t}}{\rho(x)}\right)^\delta
    \right\},
    \qquad t>0,\quad x\in\mathbb R.
\end{equation}
\end{proposition}

\begin{proof}
Fix $x\in\mathbb R$ and set $R=\rho(x)$ and
$I=(x-R,x+R)$. Note that $C_M\geq1$ by
\eqref{eq:critical-normalization} and the assumed
estimate at $r=R$.
Since $0\leq1-K_t\mathbf1(x)\leq1$, it is enough
to consider $0<t\leq R^2$.
By Lemma~\ref{lem:mass-localization},
\begin{equation}\label{eq:improved-mass-localization}
    1-K_t\mathbf{1}(x)
    \leq2\exp\left(-\frac{R^2}{4t}\right)
    +\int_0^t\int_I h_s(x-y)V(y)\,dy\,ds.
\end{equation}

We first note that, for every $r>0$,
\begin{equation}\label{eq:truncated-potential-growth}
    \int_{I\cap(x-r,x+r)}V(y)\,dy
    \leq C_M\frac{1}{r}\frac{r^{\delta}}{R^\delta}.
\end{equation}
Indeed, for $0<r\leq R$, \eqref{eq:truncated-potential-growth} follows
directly from~\eqref{eq:local_growt_condition}. For $r>R$, we use
\eqref{eq:critical-normalization} and $\delta\geq1$ to obtain
\[
    \int_{I\cap(x-r,x+r)}V(y)\,dy
    =\int_I V(y)\,dy
    =\frac1R
    \leq\frac{1}{r}\frac{r^{\delta}}{R^\delta}.
\]

For every $z\in\mathbb R$, we have
\begin{equation}\label{eq:integrated-gaussian-bound}
    \int_0^t h_s(z)\,ds
    \leq\exp\left(-\frac{|z|^2}{4t}\right)
    \int_0^t\frac{ds}{\sqrt{4\pi s}}
    =\sqrt{\frac{t}{\pi}}
    \exp\left(-\frac{|z|^2}{4t}\right).
\end{equation}
By Tonelli's theorem
and~\eqref{eq:integrated-gaussian-bound},
\[
    \int_0^t\int_I h_s(x-y)V(y)\,dy\,ds
    \leq C\sqrt{t}\int_I
    \exp\left(-\frac{|x-y|^2}{4t}\right)V(y)\,dy.
\]
We split the last integral into $|x-y|<\sqrt{t}$ and the annuli
$2^j\sqrt{t}\leq|x-y|<2^{j+1}\sqrt{t}$, $j\geq0$.
Using~\eqref{eq:truncated-potential-growth}, we obtain
\begin{align*}
    &\sqrt{t}\int_I
    \exp\left(-\frac{|x-y|^2}{4t}\right)V(y)\,dy\\&\leq
    \sqrt{t}\int_{I\cap(x-\sqrt{t},x+\sqrt{t})}V(y)\,dy
    +\sqrt{t}\sum_{j=0}^\infty e^{-4^j/4}
    \int_{I\cap(x-2^{j+1}\sqrt{t},x+2^{j+1}\sqrt{t})}V(y)\,dy\\
    &\leq
    C_M\frac{\sqrt{t}^\delta}{R^\delta}
    \left(1+\sum_{j=0}^\infty
    e^{-4^j/4}2^{(j+1)(\delta-1)}\right)\leq
    C_{\delta,C_M}\left(\frac{\sqrt{t}}{R}\right)^\delta.
\end{align*}
Finally, since $0<t\leq R^2$, $
    \exp\left(-\frac{R^2}{4t}\right)
    \leq C_\delta\left(\frac{\sqrt{t}}{R}\right)^\delta$.
Substituting these estimates into
\eqref{eq:improved-mass-localization} proves
\eqref{eq:improved-mass-loss}.
\end{proof}

We next prove a lower estimate for $1-K_t\mathbf{1}$ at
scales smaller than $\rho(x)$. Together with
Proposition~\ref{prop:improved-mass-loss}, it will give
a characterization of~\eqref{eq:local-growth}.

\begin{lemma}\label{lem:mass-loss-lower-bound}
There are absolute constants $c>0$ and $0<\eta<1$ such that
\begin{equation}\label{eq:mass-loss-lower-bound}
    1-K_{r^2}\mathbf{1}(x)
    \geq cr\int_{x-r}^{x+r}V(y)\,dy,
    \qquad x\in\mathbb R,\quad 0<r\leq\eta\rho(x).
\end{equation}
\end{lemma}

\begin{proof}
Fix $x\in\mathbb R$, set $R=\rho(x)$ and let
\[
    W(y)=V(y)\mathbf{1}_{(x-R,x+R)}(y).
\]
By \eqref{eq:critical-normalization},
\begin{equation}\label{eq:truncated-potential-mass}
    \|W\|_{L^1(\mathbb R)}
    =\int_{x-R}^{x+R}V(y)\,dy=\frac1R.
\end{equation}

Let $K_t^W$ be the heat semigroup associated with $-d^2/dy^2+W$.
We first estimate $K_t^W\mathbf{1}$ from below for small $t$.
For any nonnegative $W\in L^1(\mathbb R)$, integrating the
perturbation formula (see, e.g.,
\cite[(4.15)]{Dziubanski2026}) in the second kernel variable
and applying Tonelli's theorem gives, after the substitution
$s\mapsto t-s$,
\begin{equation}\label{eq:integrable-potential-duhamel}
    1-K_t^W\mathbf{1}(z)
    =\int_0^t\int_{\mathbb R}
      h_s(z-y)W(y)K_{t-s}^W\mathbf{1}(y)\,dy\,ds,
    \qquad t>0,\quad z\in\mathbb R.
\end{equation}
Since $0\leq K_{t-s}^W\mathbf{1}\leq1$ and
$h_s\leq(4\pi s)^{-1/2}$, \eqref{eq:truncated-potential-mass}
gives
\begin{equation}\label{eq:truncated-potential-mass-loss}
    0\leq 1-K_t^W\mathbf{1}(z)
    \leq \|W\|_{L^1(\mathbb R)}\int_0^t\frac{ds}{\sqrt{4\pi s}}
    =\frac{\sqrt t}{\sqrt\pi R},
    \qquad z\in\mathbb R.
\end{equation}
Choose $0<\eta<1$ such that $\eta/\sqrt\pi\leq1/2$, and fix
$0<r\leq\eta R$. By \eqref{eq:truncated-potential-mass-loss},
\[
    K_\tau^W\mathbf{1}(y)
    \geq 1-\frac{\sqrt\tau}{\sqrt\pi R}
    \geq 1-\frac{r}{\sqrt\pi R}
    \geq \frac12,
    \qquad y\in\mathbb R,\quad 0<\tau\leq r^2.
\]

We now apply \eqref{eq:integrable-potential-duhamel} at $t=r^2$
and $z=x$. For $r^2/2\leq s<r^2$ and $|x-y|<r$, we have
$W(y)=V(y)$ and
\[
    K_{r^2-s}^W\mathbf{1}(y)\geq\frac12,
    \qquad
    h_s(x-y)
    =\frac{1}{\sqrt{4\pi s}}
      \exp\left(-\frac{|x-y|^2}{4s}\right)
    \geq\frac{e^{-1/2}}{\sqrt{4\pi}\,r}.
\]
We get
\begin{align*}
    1-K_{r^2}^W\mathbf{1}(x)
    &\geq \frac{e^{-1/2}}{2\sqrt{4\pi}\,r}
           \int_{r^2/2}^{r^2}\int_{x-r}^{x+r}V(y)\,dy\,ds=\frac{e^{-1/2}}{4\sqrt{4\pi}}\,
      r\int_{x-r}^{x+r}V(y)\,dy.
\end{align*}
Finally, since $0\leq W\leq V$, the Feynman--Kac formula~\eqref{eq:path_integral} gives
\begin{equation}\label{eq:potential-comparison-mass}
    1-K_t\mathbf{1}(z)\geq 1-K_t^W\mathbf{1}(z),
    \qquad t>0,\quad z\in\mathbb R.
\end{equation}
Taking $t=r^2$ and $z=x$ proves \eqref{eq:mass-loss-lower-bound}.
\end{proof}

The preceding estimates show that the local growth
condition~\eqref{eq:local-growth} can be expressed in terms of $1-K_t\mathbf{1}$.

\begin{corollary}\label{cor:mass-loss-characterization}
Let $1\leq\delta\leq2$. The following conditions are equivalent:
\begin{enumerate}
    \item[(i)] There is a constant $C_M>0$ such that
    \begin{equation}\label{eq:mass-characterization-growth}
        \int_{x-r}^{x+r}V(y)\,dy
        \leq C_M\frac{1}{r}\frac{r^{\delta}}{\rho(x)^\delta},
        \qquad x\in\mathbb R,\quad 0<r\leq\rho(x).
    \end{equation}

    \item[(ii)] There is a constant $C_0>0$ such that
    \begin{equation}\label{eq:mass-characterization-semigroup}
        1-K_t\mathbf{1}(x)
        \leq C_0
        \left(\frac{\sqrt{t}}{\rho(x)}\right)^\delta,
        \qquad x\in\mathbb R,\quad 0<t\leq\rho(x)^2.
    \end{equation}
\end{enumerate}
\end{corollary}

\begin{proof}
The implication \textup{(i)}$\Rightarrow$\textup{(ii)}
is Proposition~\ref{prop:improved-mass-loss}.

Assume \textup{(ii)} and fix $x\in\mathbb R$.
Set $R=\rho(x)$ and let $\eta$ be the constant in
Lemma~\ref{lem:mass-loss-lower-bound}.
For $0<r\leq\eta R$, we have
\[
    cr\int_{x-r}^{x+r}V(y)\,dy
    \leq1-K_{r^2}\mathbf{1}(x)
    \leq C_0\left(\frac rR\right)^\delta.
\]
Dividing by $cr$ gives
$
    \int_{x-r}^{x+r}V(y)\,dy
    \leq\frac{C_0}{c}\frac{1}{r}\frac{r^{\delta}}{R^\delta}
$.
If $\eta R<r\leq R$, then
\eqref{eq:critical-normalization} implies
\[
    \int_{x-r}^{x+r}V(y)\,dy
    \leq\frac1R
    \leq\eta^{1-\delta}
    \frac{r^{\delta-1}}{R^\delta}.
\]
Combining these estimates proves \textup{(i)} with
$
    C_M=\max\left\{\frac{C_0}{c},\eta^{1-\delta}\right\}.
$
\end{proof}

\section{Comparison of the Lipschitz--Zygmund seminorms}
\label{sec:seminorm-comparison}

\subsection{Semigroup characterizations of Lipschitz--Zygmund spaces}

We first compare semigroup differences with time derivatives
and recall their relation to the classical second difference
seminorm. These two facts will allow us to use
the estimates for $H_t-K_t$ obtained from the estimates for $1-K_t\mathbf{1}$.

For $T_t=K_t$ or $T_t=H_t$, set
\[
    A_\beta^T(f)
    =
    \sup_{t>0}t^{-\beta/2}\|T_tf-f\|_{L^\infty(\mathbb R)}, \ \ \  S_\beta^T(f)
    =
    \sup_{t>0}t^{1-\beta/2}
    \|\partial_tT_tf\|_{L^\infty(\mathbb R)}.
\]
In particular, $S_\beta^K(f)=S_\beta(f)$.

The following lemma is a version of the Favard space
characterization for analytic semigroups
(cf.~\cite[Chapter~II, Proposition~5.13]{EngelNagel})
for functions satisfying $M_\beta(f)<\infty$.

\begin{lemma}\label{lem:semigroup-differences}
Let $0<\beta<2$ and let $f$ be a measurable function such
that $M_\beta(f)<\infty$. For $T_t=K_t$ or $T_t=H_t$,
we have
\begin{equation}\label{eq:semigroup-difference-equivalence}
    A_\beta^T(f)\leq\frac{2}{\beta}S_\beta^T(f),
    \qquad
    S_\beta^T(f)\leq C_\beta A_\beta^T(f),
\end{equation}
where $C_\beta$ depends only on $\beta$ and is independent
of $V$.
\end{lemma}

\begin{proof}
Assume first that $S_\beta^T(f)<\infty$.
For $0<\varepsilon<t$,
Lemma~\ref{lem:semigroups-critical-growth} gives
\[
    T_tf(x)-T_\varepsilon f(x)
    =
    \int_\varepsilon^t\partial_sT_sf(x)\,ds.
\]
Consequently,
\[
    |T_tf(x)-T_\varepsilon f(x)|
    \leq S_\beta^T(f)\int_\varepsilon^t s^{\beta/2-1}\,ds
    \leq\frac{2}{\beta}S_\beta^T(f)t^{\beta/2}
\]
for almost every $x$. Here the estimate under the integral
holds for almost every $(s,x)$ by Fubini's theorem.
Letting $\varepsilon\to0^+$ along a sequence and using
Lemma~\ref{lem:semigroup-initial-limit}, or the classical
heat approximation when $T_t=H_t$, we obtain
\[
    \|T_tf-f\|_\infty
    \leq\frac{2}{\beta}S_\beta^T(f)t^{\beta/2}.
\]
This proves the first inequality in~\eqref{eq:semigroup-difference-equivalence}.

Assume now that $A_\beta^T(f)<\infty$. Write
\[
    D_s^Tg
    =
    \left.\frac{d}{du}T_ug\right|_{u=s}.
\]
 By
\eqref{eq:heat-kernel-derivative-integral} and the
corresponding estimate for $H_s$,
\begin{equation}\label{eq:time-derivative-linfty}
    \|D_s^Tg\|_\infty\leq Cs^{-1}\|g\|_\infty,
    \qquad g\in L^\infty(\mathbb R).
\end{equation}
Let $p_t(x,y)$ denote the kernel of $T_t$. Fix $s>0$ and
$x\in\mathbb R$. By \eqref{eq:semigroup-growth-identity},
\[
    \int_{\mathbb R}p_r(x,y)T_sf(y)\,dy
    =T_{r+s}f(x),\qquad r>0.
\]
Differentiating under the integral with respect to $r$
and then setting $r=s$,  we obtain
\[
    D_s^T(T_sf)(x)
    =\int_{\mathbb R}
      \left.\partial_r p_r(x,y)\right|_{r=s}T_sf(y)\,dy
    =\left.\frac{d}{dr}T_{r+s}f(x)\right|_{r=s}
    =D_{2s}^Tf(x).
\]
By \eqref{eq:semigroup-critical-growth} with $m=0$
and \eqref{eq:critical-linear-growth},
\[
    |T_sf(y)|
    \leq C_\beta M_\beta(f)
       \bigl((\rho(0)+|y|)^\beta+s^{\beta/2}\bigr).
\]
Thus differentiation under the integral is justified
by the Gaussian derivative estimate.
Hence $D_s^Tf=D_s^T(f-T_sf)+D_{2s}^Tf$.
Iterating this identity, for every integer $n\geq1$
we obtain
\begin{equation}\label{eq:dyadic-derivative-identity}
    D_t^Tf
    =
    \sum_{j=0}^{n-1}
    D_{2^jt}^T(f-T_{2^jt}f)
    +D_{2^nt}^Tf.
\end{equation}
By~\eqref{eq:time-derivative-linfty},
\begin{align*}
    \|D_{2^jt}^T(f-T_{2^jt}f)\|_\infty
    &\leq C(2^jt)^{-1}\|f-T_{2^jt}f\|_\infty\leq CA_\beta^T(f)(2^jt)^{\beta/2-1}.
\end{align*}
Since $\beta<2$, the series of these bounds converges.
Moreover, by~\eqref{eq:large-time-derivative-limit},
\[
    D_{2^nt}^Tf(x)\longrightarrow0
    \qquad\text{for every fixed }x\in\mathbb R.
\]
Passing to the limit in~\eqref{eq:dyadic-derivative-identity}
therefore gives, for almost every $x$,
\[
    |D_t^Tf(x)|
    \leq CA_\beta^T(f)t^{\beta/2-1}
    \sum_{j=0}^\infty2^{j(\beta/2-1)}
    \leq C_\beta A_\beta^T(f)t^{\beta/2-1}.
\]
Taking the essential supremum in $x$ and then the supremum
in $t$ proves the second inequality in~\eqref{eq:semigroup-difference-equivalence}.
\end{proof}

We next relate the classical heat semigroup to second
differences. Recall that
\[
    Z_\beta(f)
    =
    \sup_{h\neq0}|h|^{-\beta}
    \|f(\cdot+h)+f(\cdot-h)-2f\|_{L^\infty(\mathbb R)}.
\]

\begin{lemma}\label{lem:classical-heat-characterization}
Let $0<\beta<2$ and let $f$ be a measurable function such
that $M_\beta(f)<\infty$. Then
\begin{equation}\label{eq:classical-heat-characterization}
    C_\beta^{-1}Z_\beta(f)
    \leq A_\beta^H(f)
    \leq C_\beta Z_\beta(f),
\end{equation}
where $C_\beta$ depends only on $\beta$.
Consequently,
\begin{equation}\label{eq:classical-heat-derivative-characterization}
    C_\beta^{-1}Z_\beta(f)
    \leq S_\beta^H(f)
    \leq C_\beta Z_\beta(f).
\end{equation}
\end{lemma}

\begin{proof}
By \eqref{eq:critical-polynomial-growth},
$(1+|\cdot|)^{-\beta}f\in L^\infty(\mathbb R)$.
Hence \cite[Theorem~3.6 and its proof]{DeLeonContrerasTorrea},
applied to the classical heat semigroup on $\mathbb R$, gives
\[
    S_\beta^H(f)\simeq Z_\beta(f).
\]
Since $A_\beta^H(f)\simeq S_\beta^H(f)$ by
Lemma~\ref{lem:semigroup-differences}, both assertions follow.
\end{proof}

\subsection{Comparison of the classical and Schr\"odinger heat semigroups}
We now compare the two semigroups on functions satisfying
the weighted size condition. The integral of the kernel difference is $1-K_t\mathbf1(x)$, while its $\beta$-th spatial moment is bounded by the corresponding moment of $h_t$.

\begin{proposition}\label{prop:semigroup-comparison}
Let $1\leq\delta\leq2$ and assume that
\begin{equation}\label{eq:comparison-mass-assumption}
    1-K_t\mathbf{1}(x)
    \leq C_0\min\big\{
        1,\left(\frac{\sqrt{t}}{\rho(x)}\right)^\delta
    \big\},
    \qquad t>0,\quad x\in\mathbb R.
\end{equation}
Let $0<\beta<2$ with $\beta\leq\delta$.
Then, for every measurable function $f$ such that
$M_\beta(f)<\infty$,
\begin{equation}\label{eq:semigroup-comparison}
    \|(H_t-K_t)f\|_{L^\infty(\mathbb R)}
    \leq C M_\beta(f)t^{\beta/2},
    \qquad t>0,
\end{equation}
where $C$ depends only on $\beta$, $\delta$, and $C_0$.
Consequently,
\begin{equation}\label{eq:semigroup-differences-comparison}
    A_\beta^H(f)\leq A_\beta^K(f)+CM_\beta(f),
    \qquad
    A_\beta^K(f)\leq A_\beta^H(f)+CM_\beta(f).
\end{equation}
\end{proposition}

\begin{proof}
Fix $t>0$ and $x\in\mathbb R$. Recall that by~\eqref{eq:heat-kernel-domination} we have
\[
    h_t(x-y)-k_t(x,y) \leq h_t(x-y),
    \qquad
    \int_{\mathbb R}(h_t(x-y)-k_t(x,y))\,dy=1-K_t\mathbf{1}(x).
\]
Using~\eqref{eq:critical-growth-centered}, we obtain
\begin{align*}
    |(H_t-K_t)f(x)|
    &\leq\int_{\mathbb R}(h_t(x-y)-k_t(x,y))|f(y)|\,dy\\
    &\leq C_\beta M_\beta(f)
    \left(
        \rho(x)^\beta\bigl(1-K_t\mathbf{1}(x)\bigr)
        +\int_{\mathbb R}h_t(x-y)|x-y|^\beta\,dy
    \right)\\
    &\leq C_\beta M_\beta(f)
    \left(
        \rho(x)^\beta\bigl(1-K_t\mathbf{1}(x)\bigr)
        +t^{\beta/2}
    \right).
\end{align*}
If $t\leq\rho(x)^2$, then
\eqref{eq:comparison-mass-assumption} gives
\[
    \rho(x)^\beta\bigl(1-K_t\mathbf{1}(x)\bigr)
    \leq C_0t^{\delta/2}\rho(x)^{\beta-\delta}
    =
    C_0t^{\beta/2}
    \left(\frac{\sqrt{t}}{\rho(x)}\right)^{\delta-\beta}
    \leq C_0t^{\beta/2},
\]
where we have used $\beta\leq\delta$.
For $t>\rho(x)^2$, we use
\[
    \rho(x)^\beta\bigl(1-K_t\mathbf{1}(x)\bigr)
    \leq\rho(x)^\beta\leq t^{\beta/2}.
\]
This proves~\eqref{eq:semigroup-comparison}.
Finally, the identities
\[
    H_tf-f=(K_tf-f)+(H_t-K_t)f
\]
and
\[
    K_tf-f=(H_tf-f)+(K_t-H_t)f
\]
give~\eqref{eq:semigroup-differences-comparison}.
\end{proof}

\subsection{Proofs of Theorem~\ref{thm:universal-characterization}
and Corollary~\ref{cor:local-growth-characterization}}

Combining the semigroup comparison with the preceding
characterizations gives the equivalence of the spatial
and semigroup norms in the stated ranges of $\beta$.

\begin{proof}[Proof of Theorem~\ref{thm:universal-characterization}]
Let $0<\beta\leq1$. By
Proposition~\ref{prop:universal-mass-loss},
condition~\eqref{eq:comparison-mass-assumption} holds
with $\delta=1$ and an absolute constant $C_0$.
Proposition~\ref{prop:semigroup-comparison} therefore
applies for every measurable $f$ with $M_\beta(f)<\infty$.

By Lemmas~\ref{lem:semigroup-differences}
and~\ref{lem:classical-heat-characterization}, we have
\begin{align*}
    S_\beta(f)\leq C_\beta A_\beta^K(f)\leq C_\beta\bigl(A_\beta^H(f)+M_\beta(f)\bigr)\leq C_\beta\bigl(Z_\beta(f)+M_\beta(f)\bigr).
\end{align*}
Conversely,
\begin{align*}
    Z_\beta(f)\leq C_\beta A_\beta^H(f)\leq C_\beta\bigl(A_\beta^K(f)+M_\beta(f)\bigr)\leq C_\beta\bigl(S_\beta(f)+M_\beta(f)\bigr).
\end{align*}
Adding $M_\beta(f)$ to these inequalities yields
\[
    C_\beta^{-1}\bigl(M_\beta(f)+Z_\beta(f)\bigr)
    \leq M_\beta(f)+S_\beta(f)
    \leq C_\beta\bigl(M_\beta(f)+Z_\beta(f)\bigr).
\]
Thus
$ \Lambda_\rho^\beta(\mathbb R)
= \Lambda_L^\beta(\mathbb R)$
with equivalent norms. All constants depend only on $\beta$.
\end{proof}

\begin{proof}[Proof of Corollary~\ref{cor:local-growth-characterization}]
Assume~\eqref{eq:local-growth} for some $1\leq\delta\leq2$,
and let $0<\beta<2$ with $\beta\leq\delta$.
Proposition~\ref{prop:improved-mass-loss} gives
\eqref{eq:comparison-mass-assumption} with a constant
depending only on $\delta$ and $C_M$.
Hence Proposition~\ref{prop:semigroup-comparison} and
Lemmas~\ref{lem:semigroup-differences}
and~\ref{lem:classical-heat-characterization} imply
\[
    M_\beta(f)+S_\beta(f)
    \simeq M_\beta(f)+A_\beta^K(f)
    \simeq M_\beta(f)+A_\beta^H(f)
    \simeq M_\beta(f)+Z_\beta(f).
\]
The comparison constants depend only on $\beta$, $\delta$,
and $C_M$. This proves the asserted equality of spaces
and equivalence of norms.
\end{proof}

\subsection{Necessity of the local growth condition}

We next prove that $(M_\beta)$ is necessary for
the estimate on smooth functions. We test the estimate
on cutoffs supported in intervals of radius comparable to
$\rho(x)$ and use Lemma~\ref{lem:mass-loss-lower-bound}.

\begin{proposition}\label{prop:necessity-local-growth}
Let $1<\beta<2$. Assume that there is a constant $C_*>0$
such that
\begin{equation}\label{eq:necessity-testing-assumption}
    S_\beta(f)
    \leq C_*\bigl(M_\beta(f)+Z_\beta(f)\bigr),
    \qquad f\in C_c^\infty(\mathbb R).
\end{equation}
Then there is a constant $C_M>0$, depending only on
$\beta$ and $C_*$, such that
\begin{equation}\label{eq:necessary-local-growth}
    \int_{x-r}^{x+r}V(y)\,dy
    \leq C_M\frac{1}{r}\frac{r^{\beta}}{\rho(x)^\beta},
    \qquad x\in\mathbb R,\quad 0<r\leq\rho(x).
\end{equation}
\end{proposition}

\begin{proof}
Choose $\varphi\in C_c^\infty((-1/2,1/2))$ such that
$0\leq\varphi\leq1$ and $\varphi=1$ on $[-1/4,1/4]$.
Fix $x\in\mathbb R$, set $R=\rho(x)$, and define
\[
    f_x(y)=R^\beta\varphi\left(\frac{y-x}{R}\right).
\]
We first show that
\begin{equation}\label{eq:normalized-cutoff-bound}
    M_\beta(f_x)+Z_\beta(f_x)\leq C_\beta,
\end{equation}
uniformly in $x$ and $V$. On the support of $f_x$, \eqref{eq:critical-lipschitz}
gives $\rho(y)\geq R/2$. Hence $M_\beta(f_x)\leq 2^\beta$. 
Moreover,
\[
    \|f_x(\cdot+h)+f_x(\cdot-h)-2f_x\|_\infty
    \leq
    \min\left\{4R^\beta,
        R^{\beta-2}\|\varphi''\|_\infty |h|^2\right\}.
\]
For $0<|h|\leq R$, we have
$R^{\beta-2}|h|^2\leq |h|^\beta$,
while for $|h|>R$, we have $R^\beta\leq |h|^\beta$.
Thus
\[
    Z_\beta(f_x)\leq\max\{4,\|\varphi''\|_\infty\},
\]
which proves \eqref{eq:normalized-cutoff-bound}.

By the assumed estimate and
\eqref{eq:normalized-cutoff-bound},
\[
    S_\beta(f_x)\leq C_{\beta,C_*}.
\]
Hence Lemma~\ref{lem:semigroup-differences} gives
\[
    \|K_tf_x-f_x\|_\infty
    \leq \frac{2}{\beta}S_\beta(f_x)t^{\beta/2}
    \leq C_{\beta,C_*}t^{\beta/2}.
\]
Since $f_x\in L^2(\mathbb R)$, the proof of
Lemma~\ref{lem:heat-kernel-estimates} shows that
$K_tf_x$ is continuous. Thus the estimate for
$K_tf_x-f_x$ holds at every point. By positivity of $K_t$,
\[
    K_tf_x(x)\leq R^\beta K_t\mathbf1(x).
\]
Consequently,
\[
    0\leq R^\beta\bigl(1-K_t\mathbf1(x)\bigr)
    \leq f_x(x)-K_tf_x(x)
    \leq C_{\beta,C_*}t^{\beta/2}.
\]
Dividing by $R^\beta$, we obtain
\[
    1-K_t\mathbf1(x)
    \leq C_{\beta,C_*}
    \left(\frac{\sqrt t}{\rho(x)}\right)^\beta,
    \qquad x\in\mathbb R,\quad t>0.
\]
Corollary~\ref{cor:mass-loss-characterization}, applied with $\delta=\beta$, now yields
\[
    \int_{x-r}^{x+r}V(y)\,dy
    \leq C_M\frac{1}{r}
        \left(\frac{r}{\rho(x)}\right)^\beta,
    \qquad x\in\mathbb R,\quad 0<r\leq\rho(x),
\]
where $C_M$ depends only on $\beta$ and $C_*$.
\end{proof}

\begin{proof}[Proof of Theorem~1.8]
\emph{(i) $\Rightarrow$ (ii).}
Suppose that $V$ satisfies $(M_\beta)$ with constant $C_M$.
Applying Corollary~1.10 with $\delta=\beta$, we obtain
\[
     \Lambda_\rho^\beta(\mathbb R)
    = \Lambda_L^\beta(\mathbb R)
\]
with equivalence constants depending only on $\beta$ and $C_M$.

\emph{(ii) $\Rightarrow$ (iii).}
Let $f\in C_c^\infty(\mathbb R)$. Since $\rho$ is bounded away
from zero on compact intervals, $M_\beta(f)<\infty$. Moreover,
\[
    \|f(\cdot+h)+f(\cdot-h)-2f\|_\infty
    \leq\min\{4\|f\|_\infty,|h|^2\|f''\|_\infty\},
    \qquad h\neq0.
\]
Since $0<\beta<2$, this gives $Z_\beta(f)<\infty$. Thus
$f\in \Lambda_\rho^\beta(\mathbb R)$, and (ii) yields
\[
    S_\beta(f)
    \leq \|f\|_{ \Lambda_L^\beta}
    \leq C\|f\|_{ \Lambda_\rho^\beta}
    = C\bigl(M_\beta(f)+Z_\beta(f)\bigr).
\]
This proves~\eqref{eq:smooth-testing}.

\emph{(iii) $\Rightarrow$ (i).}
Assume that~\eqref{eq:smooth-testing} holds with constant $C$. Proposition~\ref{prop:necessity-local-growth},
applied with $C_*=C$, gives
\[
    \int_{x-r}^{x+r}V(y)\,dy
    \leq C_M\frac{1}{r}\frac{r^{\beta}}{\rho(x)^\beta},
    \qquad x\in\mathbb R,\quad 0<r\leq\rho(x),
\]
where $C_M$ depends only on $\beta$ and $C$. This is precisely $(M_\beta)$.
\end{proof}

\section{Examples and sharpness}
\label{sec:examples}

We first consider compactly supported potentials, for which
the local growth condition can be expressed without the
radius $\rho(x)$. We then use power singularities
to show that the range of exponents in
Corollary~\ref{cor:local-growth-characterization} is sharp.
Finally, we construct a single smooth potential $V\geq1$
with $\rho(x)\simeq1$ for which the characterization fails
for every $1<\beta<2$.

\begin{lemma}\label{lem:compact-potential}
Let $V\geq0$ be a nonzero, compactly supported function
in $L^1(\mathbb R)$. Then
\begin{equation}\label{eq:compact-critical-lower}
    \rho(x)\geq\|V\|_{L^1(\mathbb R)}^{-1},
    \qquad x\in\mathbb R.
\end{equation}
In particular, $M_\beta(\mathbf{1})<\infty$ for every
$\beta>0$.

Let $1\leq\delta\leq2$. The condition~\eqref{eq:local-growth}
is equivalent to
\begin{equation}\label{eq:compact-morrey-condition}
    \sup_{x\in\mathbb R}\sup_{0<r\leq1}
    r^{1-\delta}\int_{x-r}^{x+r}V(y)\,dy<\infty.
\end{equation}
Moreover, $V$ does not belong to $RH^q(\mathbb R)$
for any $q>1$.
\end{lemma}

\begin{proof}
If $0<r\leq \|V\|_{L^1(\mathbb R)}^{-1}$,
then
\[
    r\int_{x-r}^{x+r}V(y)\,dy\leq r\|V\|_{L^1(\mathbb R)}\leq1.
\]
This proves~\eqref{eq:compact-critical-lower}.

Assume first that~\eqref{eq:local-growth} holds.
If $0<r\leq1$ and $r\leq\rho(x)$, then
\eqref{eq:local-growth} applies. By
\eqref{eq:compact-critical-lower},
$\rho(x)^{-\delta}\leq\|V\|_{L^1(\mathbb R)}^\delta$.
Consequently,
\[
    r^{1-\delta}\int_{x-r}^{x+r}V(y)\,dy
    \leq C_M\rho(x)^{-\delta}
    \leq C_M\|V\|_{L^1(\mathbb R)}^\delta.
\]
If $\rho(x)<r\leq1$, then $r\geq \|V\|_{L^1(\mathbb R)}^{-1}$ by \eqref{eq:critical-normalization},
since $1\leq \rho(x)\|V\|_{L^1(\mathbb R)}$.
As $\delta\geq1$, we have $r^{1-\delta}\leq \|V\|_{L^1(\mathbb R)}^{\delta-1}$. Thus
\[
    r^{1-\delta}\int_{x-r}^{x+r}V(y)\,dy
    \leq \|V\|_{L^1(\mathbb R)}^{\delta-1}\|V\|_{L^1(\mathbb R)}
    =\|V\|_{L^1(\mathbb R)}^\delta.
\]
Thus~\eqref{eq:compact-morrey-condition} follows.

Conversely, assume~\eqref{eq:compact-morrey-condition}.
Since $V\in L^1(\mathbb R)$ and $\delta\geq1$, there is
a constant $A>0$ such that
\begin{equation}\label{eq:compact-global-morrey}
    \int_{x-r}^{x+r}V(y)\,dy\leq Ar^{\delta-1},
    \qquad x\in\mathbb R,\quad r>0.
\end{equation}
Choose a compact interval $J$ such that $V=0$ almost everywhere
outside $J$. By \eqref{eq:critical-lipschitz},
$\rho(z)\leq \rho(0)+|z|$ for every $z\in J$. Hence
\[
    R_*:=\sup_{z\in J}\rho(z)
    \leq \rho(0)+\max_{z\in J}|z|<\infty.
\]
Fix $x\in\mathbb R$ and $0<r\leq R=\rho(x)$.
If $r\geq R/2$, then
\[
    \int_{x-r}^{x+r}V(y)\,dy
    \leq\frac1R
    \leq2^{\delta-1}\frac{r^{\delta-1}}{R^\delta}.
\]
Suppose that $r<R/2$, where $R=\rho(x)$. If
$\int_{x-r}^{x+r}V(y)\,dy=0$, the desired upper bound is immediate.
Otherwise, since $V=0$ almost everywhere outside $J$, we have
\[
    0<\int_{x-r}^{x+r}V(y)\,dy
     =\int_{(x-r,x+r)\cap J}V(y)\,dy.
\]
Thus $(x-r,x+r)\cap J$ is nonempty. Choose $z$ in this
intersection. Then $|x-z|<r$ and $\rho(z)\leq R_*$.
By \eqref{eq:critical-lipschitz},
\[
    R=\rho(x)\leq \rho(z)+|x-z|
    <R_*+r<R_*+\frac R2.
\]
Subtracting $R/2$ from both sides gives $R/2<R_*$, hence
$R<2R_*$. Using~\eqref{eq:compact-global-morrey},
we obtain
\[
    \int_{x-r}^{x+r}V(y)\,dy
    \leq A(2R_*)^\delta\frac{r^{\delta-1}}{R^\delta}.
\]
This proves~\eqref{eq:local-growth}.

Finally, suppose that $V\in RH^q(\mathbb R)$ for some
$q>1$. Then $V\in L^q(\mathbb R)$ by compact support.
For sufficiently large $R$, the reverse H\"older inequality
on $(-R,R)$ gives
\[
    (2R)^{-1/q}\|V\|_{L^q(\mathbb R)}
    \leq C(2R)^{-1}\|V\|_{L^1(\mathbb R)}.
\]
Equivalently,
\[
    \|V\|_{L^q(\mathbb R)}
    \leq C(2R)^{1/q-1}\|V\|_{L^1(\mathbb R)}.
\]
Letting $R\to\infty$ gives a contradiction.
\end{proof}

For $0<a<1$, consider
\[
    V_a(x)=|x|^{-a}\mathbf{1}_{\{0<|x|<1\}}(x),
    \qquad
    L_a=-\frac{d^2}{dx^2}+V_a.
\]
We use the notation $K_t^{(a)}=e^{-tL_a}$ and denote
the corresponding radius $\rho(x)$ by $\rho_a$.

\begin{proposition}\label{prop:power-potential}
Let $0<a<1$. Then $V_a$ satisfies~\eqref{eq:local-growth} with $\delta=2-a$. Moreover,
\begin{equation}\label{eq:power-mass-limit}
    \lim_{t\to0^+}
    t^{a/2-1}\bigl(1-K_t^{(a)}\mathbf{1}(0)\bigr)
    =
    \frac{2^{-a}\Gamma((1-a)/2)}
    {\sqrt{\pi}(1-a/2)}.
\end{equation}
\end{proposition}

\begin{proof}
We first verify $(M_{2-a})$. Fix $x\in\mathbb R$ and $r>0$.
If $|x|<2r$, then $(x-r,x+r)\subset(-3r,3r)$, so
\[
    \int_{x-r}^{x+r}V_a(y)\,dy
    \leq \int_{-3r}^{3r}|y|^{-a}\,dy
    =\frac{2(3r)^{1-a}}{1-a}.
\]
If $|x|\geq2r$, then $|y|\geq r$ on $(x-r,x+r)$, and hence
\[
    \int_{x-r}^{x+r}V_a(y)\,dy\leq 2r\cdot r^{-a}.
\]
Thus the integral is bounded by $C_a r^{1-a}$ in both cases.
Lemma~\ref{lem:compact-potential}, applied with $\delta=2-a$,
gives $(M_{2-a})$.

To prove \eqref{eq:power-mass-limit}, we first compare
$1-K_t^{(a)}\mathbf1(0)$ with $\int_0^t H_sV_a(0)\,ds$.

\medskip
\noindent\textbf{Step 1.}
Applying \eqref{eq:integrable-potential-duhamel} with $W=V_a$
and using $0\leq K_{t-s}^{(a)}\mathbf1\leq1$, we obtain
\[
    0\leq 1-K_t^{(a)}\mathbf1(x)
    \leq \int_0^t H_sV_a(x)\,ds.
\]
To bound the integral uniformly in $x$, we split at
$|y|=\sqrt{s}$. On $|y|<\sqrt{s}$ we use
$h_s(x-y)\leq(4\pi s)^{-1/2}$, while on $|y|\geq\sqrt{s}$
we have $V_a(y)\leq |y|^{-a}\leq s^{-a/2}$. Thus
\begin{equation}\label{eq:power-heat-bound}
\begin{split}
    H_sV_a(x)
    &\leq \frac{1}{\sqrt{4\pi s}}
           \int_{|y|<\sqrt{s}}|y|^{-a}\,dy
       +s^{-a/2}\int_{|y|\geq\sqrt{s}}h_s(x-y)\,dy \\&\leq\frac{1}{\sqrt{4\pi s}}\,
           \frac{2s^{(1-a)/2}}{1-a}+s^{-a/2}
     \leq C_a s^{-a/2}.
\end{split}
\end{equation}
Integrating \eqref{eq:power-heat-bound} in $s$ gives
\begin{equation}\label{eq:power-uniform-bound}
    0\leq 1-K_t^{(a)}\mathbf1(x)
    \leq \int_0^t H_sV_a(x)\,ds
    \leq C_a t^{1-a/2},
    \qquad t>0,\quad x\in\mathbb R.
\end{equation}

\medskip
\noindent\textbf{Step 2.}
Subtracting \eqref{eq:integrable-potential-duhamel}, with
$W=V_a$ and $z=0$, from $\int_0^t H_sV_a(0)\,ds$, we get
\begin{equation}\label{eq:power-duhamel-remainder}
\begin{split}
    &\int_0^t H_sV_a(0)\,ds
      -\bigl(1-K_t^{(a)}\mathbf1(0)\bigr) =
      \int_0^t\int_{\mathbb R}h_s(y)V_a(y)
      \bigl(1-K_{t-s}^{(a)}\mathbf1(y)\bigr)\,dy\,ds.
\end{split}
\end{equation}
For $0<s<t$, \eqref{eq:power-uniform-bound} gives
\[
    0\leq 1-K_{t-s}^{(a)}\mathbf1(y)
    \leq C_a(t-s)^{1-a/2}\leq C_a t^{1-a/2}.
\]
Inserting this bound into \eqref{eq:power-duhamel-remainder}
and applying \eqref{eq:power-uniform-bound} at $x=0$, we obtain
\begin{equation}\label{eq:power-remainder-bound}
    0\leq \int_0^t H_sV_a(0)\,ds
          -\bigl(1-K_t^{(a)}\mathbf1(0)\bigr)
    \leq C_a t^{1-a/2}\int_0^t H_sV_a(0)\,ds
    \leq C_a t^{2-a}.
\end{equation}

\medskip
\noindent\textbf{Step 3.}
We first compute the heat integral for $|y|^{-a}$.
By the substitution $y=2\sqrt{s}\,v$ and the definition
of the Gamma function,
\begin{equation}\label{eq:power-gaussian-integral}
\begin{split}
    H_s(|\cdot|^{-a})(0)
    &=\frac{2}{\sqrt{4\pi s}}
      \int_0^\infty e^{-y^2/(4s)}y^{-a}\,dy=\frac{2^{1-a}}{\sqrt{\pi}}s^{-a/2}
      \int_0^\infty e^{-v^2}v^{-a}\,dv
     \\&=\frac{2^{-a}\Gamma((1-a)/2)}{\sqrt{\pi}}s^{-a/2}.
\end{split}
\end{equation}
Since $V_a(y)=|y|^{-a}$ for $0<|y|<1$ and
$0\leq V_a(y)\leq |y|^{-a}\leq1$ for $|y|\geq1$,
\[
    0\leq H_s(|\cdot|^{-a})(0)-H_sV_a(0)
    \leq \int_{|y|\geq1}h_s(y)\,dy\leq1.
\]
Integrating in $s$ and using \eqref{eq:power-remainder-bound},
we conclude that
\[
    0\leq \int_0^t H_s(|\cdot|^{-a})(0)\,ds
          -\bigl(1-K_t^{(a)}\mathbf1(0)\bigr)
    \leq t+C_a t^{2-a}.
\]
Finally, integrating \eqref{eq:power-gaussian-integral} and
dividing the last inequality by $t^{1-a/2}$ gives
\[
    0\leq
    \frac{2^{-a}\Gamma((1-a)/2)}{\sqrt{\pi}(1-a/2)}
    -\frac{1-K_t^{(a)}\mathbf1(0)}{t^{1-a/2}}
    \leq t^{a/2}+C_a t^{1-a/2}.
\]
Both terms on the right tend to zero as $t\downarrow0$, since
$0<a<1$. This proves \eqref{eq:power-mass-limit}.
\end{proof}

\begin{proof}[Proof of Theorem~\ref{thm:power-sharpness}]
By Proposition~\ref{prop:power-potential},
$V_a$ satisfies the local growth condition with
$\delta=2-a$. Hence
Corollary~\ref{cor:local-growth-characterization} gives
\[
    \Lambda^{\beta}_{\rho_a}(\mathbb R)
    =
    \Lambda_{L_a}^\beta(\mathbb R),
    \qquad 0<\beta\leq2-a,
\]
with equivalent norms and constants depending only on
$a$ and $\beta$. The assertion concerning reverse
H\"older classes follows from
Lemma~\ref{lem:compact-potential}.
The asymptotic formula is
\eqref{eq:power-mass-limit}.

Let now $2-a<\beta<2$.
By~\eqref{eq:compact-critical-lower},
$M_{\beta,a}(\mathbf{1})<\infty$, and
$Z_\beta(\mathbf{1})=0$. Thus
$\mathbf{1}\in\Lambda_{\rho_a}^\beta(\mathbb R)$.
On the other hand, Lemma~\ref{lem:semigroups-critical-growth}\textup{(v)} and~\eqref{eq:power-mass-limit}
imply
\[
    t^{-\beta/2}
    \|K_t^{(a)}\mathbf{1}-\mathbf{1}\|_\infty
    \geq
    t^{-\beta/2}\bigl(1-K_t^{(a)}\mathbf{1}(0)\bigr)
    \longrightarrow\infty.
\]
Indeed, $1-a/2-\beta/2<0$.
Lemma~\ref{lem:semigroup-differences} therefore gives
$S_{\beta,a}(\mathbf{1})=\infty$.
This proves
$\mathbf{1}\notin\Lambda_{L_a}^\beta
(\mathbb R)$.
\end{proof}

\begin{proof}[Proof of Corollary~\ref{cor:smooth-potential-sharpness}]
Choose a nonnegative $\varphi\in C_c^\infty((-1,1))$ with
$\int_{\mathbb R}\varphi=1$. For $n\geq1$, set $x_n=3n$ and
$r_n=2^{-n-4}$, and let
\[
    V(x)=1+\sum_{n=1}^\infty
    \frac{1}{r_n}\varphi\left(\frac{x-x_n}{r_n}\right).
\]
The $n$-th summand is supported in $(x_n-r_n,x_n+r_n)$ and
has integral one. The sum is locally finite, so
$V\in C^\infty(\mathbb R)$ and $V\geq1$.

We first estimate $\rho(x)$. By \eqref{eq:critical-normalization}
and $V\geq1$,
\[
    1=\rho(x)\int_{x-\rho(x)}^{x+\rho(x)}V(y)\,dy
    \geq 2\rho(x)^2.
\]
On the other hand, $(x-1/4,x+1/4)$ meets the support of at most
one summand. Hence
\[
    \frac14\int_{x-1/4}^{x+1/4}V(y)\,dy
    \leq \frac14\left(\frac12+1\right)<1.
\]
By the definition of $\rho$,
\[
    \frac14\leq\rho(x)\leq\frac1{\sqrt2},
    \qquad x\in\mathbb R.
\]
Assertion \textup{(i)} follows from Theorem~\ref{thm:universal-characterization}.

Fix $1<\beta<2$. Since $\rho\geq1/4$, we have
$M_\beta(\mathbf1)\leq4^\beta$. Also, $Z_\beta(\mathbf1)=0$.
Thus $\mathbf1\in\Lambda_\rho^\beta(\mathbb R)$.

Let $\eta$ be the constant in \eqref{eq:mass-loss-lower-bound}.
Since $r_n\to0$ and $\rho(x_n)\geq1/4$, we have
$r_n\leq\eta\rho(x_n)$ for all sufficiently large $n$.
The $n$-th summand is supported in $(x_n-r_n,x_n+r_n)$
and has integral one. Formula~\eqref{eq:mass-loss-lower-bound} gives
\[
    1-K_{r_n^2}\mathbf1(x_n)
    \geq c\,r_n\int_{x_n-r_n}^{x_n+r_n}V(y)\,dy
    \geq c\,r_n.
\]
By Lemma~\ref{lem:semigroups-critical-growth}\textup{(v)}
and~\eqref{eq:semigroup-difference-equivalence} in
Lemma~\ref{lem:semigroup-differences}, we obtain
\[
    \frac{2}{\beta}S_\beta(\mathbf1)
    \geq A_\beta^K(\mathbf1)
    \geq r_n^{-\beta}\bigl(1-K_{r_n^2}\mathbf1(x_n)\bigr)
    \geq c\,r_n^{1-\beta}.
\]
Since $\beta>1$ and $r_n\to0$, it follows that
$S_\beta(\mathbf1)=\infty$.
\end{proof}

\section*{Declarations}

\subsection*{Use of Generative AI and AI-Assisted Technologies}
During the preparation of this manuscript, the author utilized OpenAI's GPT (GPT-6.2-Astra) to assist with initial proof strategy brainstorming, locating standard references in textbooks, language refinement, typesetting equations, drafting preliminary standard technical lemmas, and formulating a more concise probabilistic proof of Lemma~3.1.

The author thoroughly reviewed, verified, and edited all content—including all mathematical arguments and cited references—and takes full responsibility for the accuracy, mathematical correctness, and overall integrity of the final published work.

\subsection*{Competing Interests}
The authors declare no competing financial or non-financial interests directly relevant to the content of this article.

\subsection*{Data Availability}
Data sharing is not applicable to this article as no datasets were generated or analyzed during the current study.

 \end{document}